\documentclass[a4paper,11pt]{amsart}
\usepackage{amsmath, amsfonts, amsthm}
\usepackage{amssymb,mathrsfs, verbatim}
\usepackage{graphicx,amstext}
\usepackage{amsmath}
\usepackage{mathtools}
\usepackage{amssymb}
\usepackage{latexsym}
\usepackage{ mathrsfs }
\usepackage{enumerate}
\usepackage[USenglish]{babel}
\usepackage{xcolor}

\usepackage[latin1]{inputenc}
\newcommand{\R}{\mathbb R}

\newcommand{\N}{\mathbb N}

\def\norm#1{\|#1\|}

\numberwithin{equation}{section}

\newtheorem{theorem}{Theorem}[section]
\newtheorem{proposition}{Proposition}[section]
\newtheorem{remark}{Remark}[section]
\newtheorem{lemma}{Lemma}[section]

\begin{document}
\title{Nonlinear smoothing effect for the critical g-KdV equation on the half-lines}
\author{M\'arcio Cavalcante  
	and Darliton Cezario Rom\~ao}
\address{\emph{Instituto de Matem\'{a}tica, Universidade Federal de Alagoas (UFAL), Macei\'o (AL), Brazil}}
\email{marcio.melo@im.ufal.br}

\address{\emph{Instituto Federal de Alagoas (IFAL), Alagoas, Brazil, and Instituto de Matem\'{a}tica, Universidade Federal de Alagoas (UFAL), Macei\'o (AL), Brazil}}

\email{darliton.romao@ifal.edu.br}

\date{}

\begin{abstract}
We study the nonlinear smoothing effect for the initial-boundary value problem
for the $L^2$-critical (quintic) generalized Korteweg--de Vries equation on the
half-lines, with Dirichlet data on the right half-line and Dirichlet-Neumann
data on the left half-line. For initial data in $H^s$, $0<s<\tfrac32$,
$s\neq\tfrac12$, and boundary data in the natural trace spaces, we show that the
solution splits as the sum of the solution of the linear problem with the same
data and a nonlinear component which is $\alpha$ more regular, both in space and
in its time traces, for every $0<\alpha<\min\{4s,\tfrac12,\tfrac32-s\}$. As a
by-product we obtain local existence in $H^s(\mathbb{R}^{\pm})$ in the same
range of $s$. Following the splitting strategy of Compaan and Tzirakis (2020), the
nonlinear component is constructed by a contraction argument in Bourgain
spaces $X^{s,b}$ with $b>\tfrac12$. 
The proof combines three ingredients: a new estimate for Holmer's boundary
forcing operators in $X^{s,b}$ with $b>1/2$, the sharp nonlinear smoothing
estimate of Correia and Leite (2025), and a new estimate for the correction
term which controls the time trace of the Duhamel term at regularities
above $1/2$.

\end{abstract}



\maketitle

%%%%%%%%%%%%%%%%%%%%%%%%%%%%%%%%%%%%%%%%%%%%%%%%%%%%%%%%%%%%%%%%%%%%%%%%%%%%
%%%%%%%%%%%%%%%%%%%%%%%%%%%%%%%%%%%%%%%%%%%%%%%%%%%%%%%%%%%%%%%%%%%%%%%%%%%%

%%%%%%%%%%%%%%%%%%%%%%%%%
\section{Introduction}
\label{INTRO}

\subsection{The g-KdV model on the half-line} In this work we study the following models on the half-lines
	\begin{equation}
	\begin{cases}
		u_t + u_{xxx} + (u^{5})_x = 0, & x > 0, \ t > 0, \\
		u(x,0) = u_0(x), & x > 0, \\
		u(0,t) = g(t), & t > 0
	\end{cases}
	\label{eq:pvif-positivo}
\end{equation}
and 
	\begin{equation}
	\begin{cases}
		u_t + u_{xxx} + (u^{5})_x = 0, & x < 0, \ t > 0, \\
		u(x,0) = u_0(x), & x < 0, \\
		u(0,t) = g_1(t), & t > 0, \\
		u_x(0,t) = g_2(t), & t > 0.
	\end{cases}
	\label{eq:pvif-negativo}
\end{equation}

The IBVP \eqref{eq:pvif-positivo} is usually considered in the setting
\begin{equation}\label{setting_A}
	(u_0,g)\in H^{s}(\R^+)\times H^{\frac{s+1}{3}}(0,T), \,\,\mbox{for}\,\, s\in\R,
\end{equation}
and the IBVP \eqref{eq:pvif-negativo} is considered in the setting
\begin{equation}\label{setting_B}
	(u_0,g_1,g_2)\in H^{s}(\R^-)\times H^{\frac{s+1}{3}}(0,T)\times H^{\frac{s}{3}}(0,T), \,\,\mbox{for}\,\, s\in\R.
\end{equation}

The different number of boundary conditions for the IBVPs on the right and left half-lines is natural; we refer the reader to \cite{Mugnolo} for a nice explanation.

These settings are natural because of the following localized smoothing effects for the linear evolution \cite{KPV}
\begin{align*}
	&\|\psi(t) e^{-t\partial_x^3}\phi(x)\|_{C\big(\mathbb{R}_x;\; H^{(s+1)/3}(\mathbb{R}_t)\big)}\lesssim \|\phi\|_{H^s(\mathbb{R})},
\end{align*}
and

\begin{align*}
	&\|\psi(t)\partial_x e^{-t\partial_x^3}\phi(x)\|_{C\big(\mathbb{R}_x;\; H^{s/3}(\mathbb{R}_t)\big)}\lesssim \|\phi\|_{H^s(\mathbb{R})},
\end{align*}
where $\psi(t)$ is a smooth cutoff function and $e^{-t\partial_x^3}$ denotes the linear homogeneous Airy group on $\mathbb{R}$.

In \cite{CK} Colliander and Kenig studied the existence of solutions for g-KdV equation on the positive half-line, by using the forcing operator method based on the Riemann--Liouville fractional integral. In particular, for the critical nonlinearity they obtained local existence of solutions in $C([0,T];H^s(\R^+))$ for $s\in\{0\}\cup(\frac12,1]$, where in the case $s\in(\frac12,1]$ the compatibility condition $u_0(0)=g(0)$ is assumed. For $0<s<\frac12$, local well-posedness in the critical case is stated in \cite[Remark~7.2]{CK}, where only an indication of the proof is given.

Smoothing results of this type were first obtained by Linares and Scialom \cite{Linares} for the modified Korteweg--de Vries equation on the real line $\R$, and by Bourgain \cite{Bourgain2} for the cubic NLS on $\R^2$. A generalization to $\R^n$ was obtained by Keraani and Vargas \cite{ker}; see also \cite{Compaan} for the cubic NLS on $\R$. Erdo\u{g}an and Tzirakis \cite{ET} obtained a gain of regularity for the NLS on the torus. Important contributions for models posed on the half-line were given by Tzirakis and collaborators \cite{CT,tzirakis,ET1,ET2}.

More recently, a systematic approach to nonlinear smoothing in dispersive equations was introduced by Correia, Oliveira and Silva \cite{Correia2024}. They showed that the improved regularity of the Duhamel integral term can be derived from specific spatial frequency-restricted multiplier estimates, successfully applying this methodology to obtain smoothing results for the quartic Korteweg-de Vries, modified Zakharov-Kuznetsov, and cubic/quintic nonlinear Schr\"odinger equations. The quintic KdV equation on the line was treated by Correia and Leite \cite{Correia2025}.

In the context of IBVPs on the positive half-line, in their study of the quartic generalized Korteweg--de Vries equation, Compaan and Tzirakis \cite{Compaan2020} established sharp local well-posedness for the initial and boundary value problem posed on the right half-line. A fundamental innovation in their approach is the technique of splitting the solution into distinct linear and nonlinear components. This decomposition is crucial because it bypasses standard restrictions, allowing the nonlinear multilinear estimates to be carried out in the Fourier restriction space $X^{s,b}$ with a dispersive weight $b > \frac{1}{2}$. By recovering the associated loss of spatial regularity through nonlinear smoothing estimates, their splitting methodology effectively resolves the fact that the full nonlinear Duhamel term on the half-line is otherwise never in $X^{s,b}$ for $b > \frac{1}{2}$.

To the best of our knowledge, the nonlinear smoothing effect for the critical
g-KdV IBVPs \eqref{eq:pvif-positivo} and \eqref{eq:pvif-negativo} has not been
studied before. The purpose of this paper is to establish it on both half-lines.
As a by-product we obtain local existence of solutions for these problems
in $H^s$, $0<s<\tfrac32$, $s\neq\tfrac12$, with an existence time depending only
on the norms of the data. For the right half-line \eqref{eq:pvif-positivo} this
recovers, by a different method, the existence result of \cite{CK} for
$\tfrac12<s\le1$, gives a complete proof in the range $0<s<\tfrac12$, and, to our
knowledge, is new for $1<s<\tfrac32$. For the KdV equation, the problem on the left
half-line, with two boundary conditions, was studied by Faminskii
\cite{Fam99,Fam07} and by Holmer \cite{Holmerkdv}, who proved local well-posedness
in $H^s(\R^-)$ for $-\tfrac34<s<\tfrac32$, $s\neq\tfrac12$.
Also to our knowledge, the problem on the
negative half-line \eqref{eq:pvif-negativo} had not been treated in the
literature.

Our approach follows the splitting strategy of Compaan and Tzirakis
\cite{Compaan2020}. The solution is written as $u=v+w$, where $v$ solves the
linear problem with the given initial and boundary data, while the nonlinear component $w$ is
constructed by a contraction argument in a Bourgain space $X^{s+\alpha,b}$ with
$b>\tfrac12$, which is the natural setting for the modern multilinear smoothing
estimates \cite{Correia2024,Correia2025}. Three ingredients are needed to close
the argument.
\begin{enumerate}
\item[(i)] The nonlinear component $w$ carries its own boundary correction,
built with Holmer's forcing operators $\mathcal L^{\lambda}_{\pm}$
\cite{Holmerkdv}, and this correction must live in $X^{s+\alpha,b}$ with
$b>\tfrac12$. The classical estimates for these operators are restricted to
$b<\tfrac12$. In Lemma~\ref{lem:boundary-bourgain-b12} we show that
$\|\theta\mathcal L^\lambda_\pm f\|_{X^{s,b}}\lesssim\|f\|_{H^{\frac{s+1}{3}+\varepsilon}}$
for $b=\tfrac12+\varepsilon$, i.e.\ the restriction $b<\tfrac12$ can be removed at
the price of an arbitrarily small loss of regularity in the boundary datum.
This is the main linear contribution of the paper and is of independent
interest.
\item[(ii)] The boundary datum fed into $\mathcal L^\lambda_\pm$ is the time
trace at $x=0$ of the Duhamel term of $w$, at regularity $s+\alpha$. When
$s+\alpha>\tfrac12$ this trace is not controlled by the $X^{s+\alpha,b'}$ norm
alone; following \cite{Compaan2020} we control it by an additional $L^2$
correction term.
\item[(iii)] The nonlinear smoothing estimate in $X^{s,b}$ for the quintic
nonlinearity, due to Correia and Leite \cite{Correia2025}, which gives the
restriction $\alpha<4s$.
\end{enumerate}
The remaining restriction $s+\alpha<\tfrac32$ comes from the range of the
parameter $\lambda$ in Lemma~\ref{lem:boundary-bourgain-b12}.

We now state the main results of this work. For $0<s<\tfrac32$ we
set
\begin{equation}\label{ganho}
\alpha_{\max}(s):=\min\Big\{4s,\ \tfrac12,\ \tfrac32-s\Big\}.
\end{equation}

\begin{theorem}[Nonlinear smoothing for the right IBVP \eqref{eq:pvif-positivo}]
	\label{teo:boa-colocacao}
	Let $0<s<\tfrac32$, $s\neq\tfrac12$, and $0<\alpha<\alpha_{\max}(s)$. Let
	$(u_0, g) \in H^s(\mathbb{R}^+) \times H^{\frac{s+1}{3}}(\mathbb{R}^+)$
	satisfy the compatibility condition $u_0(0)=g(0)$ when $s>\tfrac12$.
	Then there exists a time $T > 0$, depending only on the norms of the data,
	and a solution $u\in C([0,T];H^s(\R^+))$ of IBVP \eqref{eq:pvif-positivo} on
	$\R^+\times(0,T)$, such that $u = v + w$, where:
	\begin{itemize}
		\item $v \in C([0,T];H^{s}(\R^+))$ is the linear component solving
		\begin{equation}
		\begin{cases}
			v_t + v_{xxx} = 0, & x\in \R^+, \ t > 0, \\
			v(x,0) = u_0(x), & x\in \R^+, \\
			v(0,t) = g(t), & t > 0;
		\end{cases}
		\label{linear_pos}
		\end{equation}
		\item $w \in C([0,T];H^{s+\alpha}(\R^+))\cap C(\R^+;H^{\frac{s+1+\alpha}{3}}(0,T))$
		is the nonlinear component solving
		\begin{equation}
		\begin{cases}
			w_t + w_{xxx} + ((w+v)^{5})_x = 0, & x\in \R^+, \ t > 0, \\
			w(x,0) = 0, & x\in \R^+, \\
			w(0,t) = 0, & t > 0.
		\end{cases}
		\label{eq:pvif-positivo-nonlinear}
		\end{equation}
	\end{itemize}
\end{theorem}

\begin{remark}\label{rem:alphamax-intro}
The three terms in \eqref{ganho} have different origins: $4s$ is the gain of
the nonlinear smoothing estimate of Correia and Leite in $X^{s,b}$
(Proposition~\ref{teo:smoothing-x}); $\tfrac12$ comes from the estimate of the
$L^2$ correction term controlling the time trace of the Duhamel term
(Proposition~\ref{prop:correction-quintic}), and it is the same threshold that
appears in the quartic case \cite{Compaan2020}; $\tfrac32-s$ is the range in
which a parameter $\lambda$ satisfying the hypotheses of
Lemma~\ref{lem:boundary-bourgain-b12} at regularity $s+\alpha$ exists. The
restriction $s\neq\tfrac12$ is the usual one for boundary value problems in
$H^s(\R^+)$ and is related to the compatibility condition; see
Section~\ref{subsec:linear}. In particular $\alpha_{\max}(s)=\tfrac12$ for every
$s\in[\tfrac18,1]$.
\end{remark}

Also, we have a similar result for the negative half-line.
	\begin{theorem}[Left IBVP \eqref{eq:pvif-negativo}]
	\label{teo:boa-colocacao-left}
	Let $0<s<\tfrac32$, $s\neq\tfrac12$, and $0<\alpha<\alpha_{\max}(s)$. Let
	\[
	(u_0, g_1, g_2) \in H^s(\mathbb{R}^-) \times H^{\frac{s+1}{3}}(\mathbb{R}^+) \times H^{\frac{s}{3}}(\mathbb{R}^+)
	\]
	satisfy the compatibility condition $u_0(0)=g_1(0)$ when $s>\tfrac12$.
	Then there exists a time $T > 0$, depending only on the norms of the data,
	and a solution $u\in C([0,T];H^s(\R^-))$ of IBVP \eqref{eq:pvif-negativo} on
	$\R^-\times(0,T)$, such that $u = v + w$, where:
	\begin{itemize}
		\item $v \in C([0,T];H^{s}(\R^-))$ is the linear component solving
		\begin{equation}
	\begin{cases}
		v_t + v_{xxx} = 0, & x \in \R^-, \ t > 0, \\
		v(x,0) = u_0(x), & x \in \R^-, \\
		v(0,t) = g_1(t), & t > 0,	\\
		v_x(0,t) = g_2(t), & t > 0;
	\end{cases}
	\label{linear_neg}
\end{equation}
		\item $w \in C([0,T];H^{s+\alpha}(\R^-))\cap C(\R^-;H^{\frac{s+1+\alpha}{3}}(0,T))$
		is the nonlinear component solving
		\begin{equation}
	\begin{cases}
		w_t + w_{xxx} + ((w+v)^{5})_x = 0, & x \in \R^-, \ t > 0, \\
		w(x,0) = 0, & x \in \R^-, \\
		w(0,t) = 0, & t > 0,\\
		w_x(0,t) = 0, & t > 0.
	\end{cases}
	\label{eq:pvif-negativo-nonlinear}
\end{equation}
	\end{itemize}
\end{theorem}
	\medskip

\subsection{Organization of the paper}

In Section~\ref{notations} we fix the notation, introduce the function spaces
and recall some elementary facts about Sobolev spaces on the half-line, Bourgain
spaces and the Riemann--Liouville fractional integral. Section~\ref{linearversion}
collects the estimates for the Airy group. Section~\ref{boundary} is devoted to
the Duhamel boundary forcing operators of Holmer: after recalling their
definition and classical properties, we prove in Section~\ref{subsec:b12} the
estimate in $X^{s,b}$ with $b>\tfrac12$ (Lemma~\ref{lem:boundary-bourgain-b12}).
Section~\ref{sec:nonlinear} contains the nonlinear estimates: the estimates for
the Duhamel operator, including the time trace estimate with the $L^2$
correction term (Lemma~\ref{lem:duhamel-holmer}), the nonlinear smoothing
estimate of Correia and Leite (Proposition~\ref{teo:smoothing-x}), and the
quintic estimate for the correction term
(Proposition~\ref{prop:correction-quintic}). Theorem~\ref{teo:boa-colocacao} is
proved in Section~\ref{sec:proof} and Theorem~\ref{teo:boa-colocacao-left} in
Section~\ref{sec:proof-left}.

\section{Notations and function spaces}\label{notations}
In this section we fix the notations, and collect some preliminary results.

\medskip
Let $\mathbb{R}^{+}=(0, \infty)$. For positive real numbers $x, y \in \mathbb{R}^{+},$ we mean $x \lesssim y$ by $x \leq C y$ for some $C>0 .$ Also, $x \sim y$ means $x \lesssim y$ and $y \lesssim x$. Similarly, $\lesssim{ }_{a}$ and $\sim_{a}$ can be defined, where the implicit constants depend on $a$.

\medskip
For $\phi\in S(\mathbb{R})$, we define the Fourier transform of $\phi$ by  
$
\hat{\phi}(\xi)=\int_\R e^{-i\xi x}\phi(x)dx
$
and the  inverse transform  by
$
\check{\phi}(\xi)=\dfrac{1}{2\pi}\int_\R e^{i\xi x}\phi(x)dx
$.
For $s\in \R$  the fractional Sobolev space is denoted by
$
H^s(\R)=\left\lbrace  u\in \mathcal{S}':\int_\R(1+|\xi|^2)^s|\hat{u}(\xi)|^2d\xi<\infty
\right\rbrace
$
 with norm 
$$
\Vert u \Vert_{H^s(\R)}^2=\int_\R(1+|\xi|^2)^s|\hat{u}(\xi)|^2d\xi,\quad \text{for all } u\in H^s(\R).
$$

\medskip
The homogeneous Sobolev space is defined by $
\dot{H}^s(\R)=\left\lbrace  u\in \mathcal{S}':\int_\R|\xi|^{2s}|\hat{u}(\xi)|^2d\xi<\infty
\right\rbrace
$
with norm
$
\Vert u \Vert_{\dot{H}^s(\R)}^2=\int_\R|\xi|^{2s}|\hat{u}(\xi)|^2d\xi
$
for all $u\in \dot{H}^s(\R)$. For $s\geq 0$ we say that $\phi \in H^s(\mathbb{R}^+)$ if there exists $\tilde{\phi}\in H^s(\mathbb{R})$ such that $\phi(x)=\tilde{\phi}(x)$ for $x>0$; in this case we set $\|\phi\|_{H^s(\mathbb{R}^+)}=\inf_{\tilde{\phi}}\|\tilde{\phi}\|_{H^{s}(\mathbb{R})}$. For $s\geq 0$ define
$$
H_0^s(\mathbb{R}^+)=\{\phi \in H^{s}(\mathbb{R}^+);\,\text{supp}\ \phi\ \subset[0,\infty) \}.
$$

\medskip
We also define $C_0^{\infty}(\mathbb{R}^+)=\{\phi\in C^{\infty}(\mathbb{R});\, \text{supp}\ \phi\subset [0,\infty)\}$ and $C_{0,c}^{\infty}(\mathbb{R}^+)$ as those members of $C_0^{\infty}(\mathbb{R}^+)$ with compact support. We remark that $C_{0,c}^{\infty}(\mathbb{R}^+)$ is dense in $H_0^s(\mathbb{R}^+)$ for all $s\in \mathbb{R}$. Throughout the paper, we fix a cutoff function $\psi \in C_0^{\infty}(\mathbb{R})$ such that $\psi(t)=1$ if $t\in[-1,1]$ and supp $\psi\subset [-2,2]$ and $\psi_T(t)=\psi(t/T)$. For $s,b\in \mathbb{R}$ we introduce the Bourgain spaces $X^{s,b}$ associated with the linear KdV equation as the completion of $\mathcal S(\mathbb{R}^2)$ under the norm
$$
\|u\|_{X^{s,b}}=\left(\int\int \langle \xi\rangle^{2s} \langle \tau-\xi^3\rangle^{2b} |\hat{u}(\xi,\tau)|^2d\xi d\tau\right)^{\frac{1}{2}},
$$
where $\langle \xi\rangle=1+|\xi|$. We also use the notation $\|F\|_{X^{s,b}}$ for the restriction of $\widehat F$ as above when $F$ is only defined on $\R\times\R$ through its Fourier transform, and $W_\R(t)=e^{-t\partial_x^3}$ for the Airy group defined in Section~\ref{linearversion}.

\medskip
The following lemma states elementary properties of the Sobolev spaces. For the proofs we refer the reader to \cite{CK} (Lemma~2.3 and Propositions~2.5 and 2.8) and to \cite[Lemmas~4.1 and 4.2]{Holmerkdv}.

\begin{lemma}\label{sobolevh0}
	Let $s\in\R$. Then:
	\begin{itemize}
	\item[(i)] For each $f\in H^s(\mathbb{R})$ with $s\in(-\frac{1}{2},\frac{1}{2})$, we have
$$
\|\chi_{(0,+\infty)}f\|_{H^s(\mathbb{R})}\lesssim \|f\|_{H^s(\mathbb{R})}.
$$
	\item[(ii)] For each $f\in H^s(\mathbb{R}^+)$ with $s\in(-\frac{1}{2},\frac{1}{2})$ and supp$ f\subset [0,1] $, we have
		\begin{equation}
	\|f\|_{\dot{H}_0^s(\mathbb{R}^+)}\sim \|f\|_{H_0^s(\mathbb{R}^+)}.\nonumber
	\end{equation}
	\item[(iii)] For each $f\in  H_0^s(\mathbb{R}^+)$, we have
	$$
	\|\psi f\|_{H_0^s(\mathbb{R}^+)}{\lesssim} \|f\|_{H_0^s(\mathbb{R}^+)}.
	$$
	\item[(iv)] For each $f\in \dot{H}^s(\mathbb{R})$, with $s\in(0,\frac{1}{2})$, we have
	$$
	\|\psi f\|_{H^s(\mathbb{R})}{\lesssim_{\psi,s}} \|f\|_{\dot{H}^{s}(\mathbb{R})}.
	$$

	\end{itemize}
	\end{lemma}

%\begin{proof}
%	See Lemma 2.8 in \cite{CK}.
%	\end{proof}
%%%%%%%%%%%%%%%%%%%%%%%%%%%%%%%%%%%%%%%%%%%%%%%%%%%%%%%%%%%%%%%%%%%%%%%%%%%%%%%
%%%%%%%%%%%%%%%%%%%%%%%%%%%%%%%%%%%%%%%%%%%%%%%%%%%%%%%%%%%%%%%%%%%%%%%%%%%%%%%
%%%%%%%%%%%%%%%%%%%%%%%%%%%%%%%%%%%%%%%%%%%%%%%%%%%%%%%%%%%%%%%%%%%%%%%%%%%%%%%%

The following lemma on Bourgain spaces can be found in \cite{Tao} and \cite{GVT}.
\begin{lemma}\label{gvt2}
	Let $\psi(t)$ be a Schwartz function in time. Then, we have 
	\begin{itemize}
\item[(i)] $\norm{\psi(t)f}_{X^{s,b}} \lesssim_{\psi,b} \norm{f}_{X^{s,b}}$;
\\
\item[(ii)]	$\|\psi_{T}w\|_{ X^{s,b'}}\lesssim T^{b-b'}\|w\|_{ X^{s,b}},\ \text{for}\ -\frac{1}{2}< b'< b\leq 0,\ \text{or},\ 0\leq b'<b<\frac{1}{2}$.
	\end{itemize}
\end{lemma}

%%%%%%%%%%%%%%%%%%%%%%%%%%%%%%%%%%%%%%%%%%%%%%%%%%%%%%%%%%%%%%%%%%%%%%%%%%%%%%%%%%%%
\subsection{Riemann-Liouville fractional integral}
The tempered distribution $\frac{t_+^{\alpha-1}}{\Gamma(\alpha)}$ is defined as a locally integrable function for Re $\alpha>0$ by
$
\left \langle \frac{t_+^{\alpha-1}}{\Gamma(\alpha)},\ f \right \rangle=\frac{1}{\Gamma(\alpha)}\int_0^{+\infty} t^{\alpha-1}f(t)dt.
$
For Re $\alpha>0$, we have that
\begin{equation}\label{derivada}
\frac{t_+^{\alpha-1}}{\Gamma(\alpha)}=\partial_t^k\left( \frac{t_+^{\alpha+k-1}}{\Gamma(\alpha+k)}\right),\ \text{for all}\ k\in\mathbb{N}.
\end{equation}
This expression can be used to extend the definition, (in the sense of distributions) of $\frac{t_+^{\alpha-1}}{\Gamma(\alpha)}$ to all $\alpha \in \mathbb{C}$. A change of contour  calculation shows that
$
\left(\frac{t_+^{\alpha-1}}{\Gamma(\alpha)}\right)^{\widehat{}}(\tau)=e^{-\frac{1}{2}\pi i\alpha}(\tau-i0)^{-\alpha},$
where $(\tau-i0)^{-\alpha}$ is the distributional limit. 

\medskip
If $f\in C_0^{\infty}(\mathbb{R}^+)$, we define
$
\mathcal{I}_{\alpha}f=\frac{t_+^{\alpha-1}}{\Gamma(\alpha)}*f.
$
It follows that,
  for Re $\alpha>0$, $$\mathcal{I}_{\alpha}f(t)=\frac{1}{\Gamma(\alpha)}\int_0^t(t-s)^{\alpha-1}f(s)ds,\;\;\;\;t>0.$$
Now, for Re $\alpha\leq0$, there exist $\tau\in\N\cup\{0\}$ such that $-\tau\leq \text{Re }\alpha<-\tau+1$, then from \eqref{derivada} we can define
\begin{equation*}
\mathcal{I}_{\alpha}f(t)=\frac{1}{\Gamma(\alpha+\tau+1)}\int_0^t(t-s)^{\alpha+\tau}f^{(\tau+1)}(s)ds, \;\;\;\;t>0.
\end{equation*}
where $f^{(\tau+1)}$ denotes the $(\tau+1)$-derivative of $f$.

\medskip
We can extend the definition of $\mathcal{I}_{\alpha}f$ for $t\leq0$, as follows (without loss of generality we use the same notation)
\begin{equation}
\mathcal{I}_{\alpha}f(t)=\begin{cases}
\frac{1}{\Gamma(\alpha)}\int_0^t(t-s)^{\alpha-1}f(s)ds,&t>0,
\\[5pt]
0,& t\leq 0.
\end{cases}
\end{equation}

\medskip
Moreover,
$\mathcal{I}_0f=f,\ \mathcal{I}_1f(t)=\int_0^tf(s)ds,$ and $\mathcal{I}_{-1}f=f'$. Also $\mathcal{I}_{\alpha}\mathcal{I}_{\beta}=\mathcal{I}_{\alpha+\beta}.$
The following lemma, whose proof can be found in \cite{Holmerkdv}, states some useful properties of the Riemann-Liouville fractional integral operator.
\begin{lemma}\label{estiR-L}
	If $f\in C_0^{\infty}(\mathbb{R}^+)$, then 
	\begin{itemize}
	\item[(i)] For all $\alpha \in \mathbb{C}$, we have $\mathcal{I}_{\alpha}f\in C_0^{\infty}(\mathbb{R}^+)$.
	
	\medskip
	\item[(ii)] For all $0\leq \alpha <\infty$ and $s\in\R$, then 
	$$
	\|\mathcal{I}_{-\alpha}h\|_{H_0^s(\mathbb{R}^+)}\lesssim \|h\|_{H_0^{s+\alpha}(\mathbb{R}^+)}.
	$$

	\item[(iii)] For all $0\leq \alpha <\infty$, $s\in \mathbb{R}$ and $\mu\in C_0^{\infty}(\mathbb{R})$, then
$$
\|\mu\mathcal{I}_{\alpha}h\|_{H_0^s(\mathbb{R}^+)}{\lesssim_{\mu}} \|h\|_{H_0^{s-\alpha}(\mathbb{R}^+)}.
$$

	\end{itemize}
\end{lemma}
For more details on the distribution $\frac{t_+^{\alpha-1}}{\Gamma(\alpha)}$ see \cite{Fr}.
%%%%%%%%%%%%%%%%%%%%%%%%%%%%%%%%%%%%%%%%%%%%%%%%%%%%%%%%%%%%%%%%%%%%%%%%%%%%%%%%%%%%

\section{Linear estimates}\label{linearversion}

We define the unitary group associated to the linearized KdV equation
$$
W_\R(t)\phi(x):=e^{-t\partial_x^3}\phi=\dfrac{1}{2\pi}\int_\R e^{ix\xi}e^{it\xi^3}\hat{\phi}(\xi)d\xi.
$$
 Then $v(x,t)=W_\R(t)\phi(x)$ solves 
\begin{equation}\label{linear}
\begin{cases}
v_t(x,t)+v_{xxx}(x,t) =0,& (x,t)\in\mathbb{R}\times\mathbb{R},
\\[5pt]
v(x,0)=\phi(x),& x\in\mathbb{R}.
\end{cases}
\end{equation}

The following lemma describes the fundamental properties of the unitary group associated with the linear KdV equation.
\begin{lemma}[Lemma 5.5 of \cite{Holmerkdv}]
			\label{lem:holmer-5.5}
			Let $s\in\mathbb{R}$ and let $\theta \in C_0^\infty(\mathbb{R})$ be a cutoff function. Then
			\begin{enumerate}
				\item[(a)] \textbf{(Space traces)}
				\[
				\left\|W_\R(t)\phi(x)\right\|_{C(\mathbb{R}_t;H_x^s)}
				\le C \|\phi\|_{H^s}.
				\]
				
				\item[(b)] \textbf{(Time traces)}
				\[
				\left\|
				\theta(t)W_\R(t)\phi(x)
				\right\|_{C(\mathbb{R}_x;H_t^{\frac{s+1}{3}})}
				\le C \|\phi\|_{H^s}.
				\]
				
				\item[(c)] \textbf{(derivative time traces)}
				\[
				\left\|
				\theta(t)\partial_x W_\R(t)\phi(x)
				\right\|_{C(\mathbb{R}_x;H_t^{\frac{s}{3}})}
				\le C \|\phi\|_{H^s}.
				\]
				
				\item[(d)] \textbf{(Bourgain space estimate)}
				For $0 < b < 1$,
				\[
				\left\|
				\theta(t)W_\R(t)\phi(x)
				\right\|_{X^{s,b}}
				\le C \|\theta\|_{H^1} \|\phi\|_{H^s},
				\]
				where the constant $C$ is independent of $\theta$.
			\end{enumerate}
		\end{lemma}

%%%%%%%%%%%%%%%%%%%%%%%%%%%%%%%%%%%%%%%%%%%%%%%%%%%%%%%%%%%%%%%%%%%%%%%%%%%%%%%%
%%%%%%%%%%%%%%%%%%%%%%%%%%%%%%%%%%%%%%%%%%%%%%%%%%%%%%%%%%%%%%%%%%%%%%%%%%%%%%%%
%%%%%%%%%%%%%%%%%%%%%%%%%%%%%%%%%%%%%%%%%%%%%%%%%%%%%%%%%%%%%%%%%%%%%%%%%%%%%%%%
%%%%%%%%%%%%%%%%%%%%%%%%%%%%%%%%%%%%%%%%%%%%%%%%%%%%%%%%%%%%%%%%%%%%%%%%%%%%%%%%%
%%%%%%%%%%%%%%%%%%%%%%%%%%%%%%%%%%%%%%%%%%%%%%%%%%%%%%%%%%%%%%%%%%%%%%%%%%%%%%%%%
%%%%%%%%%%%%%%%%%%%%%%%%%%%%%%%%%%%%%%%%%%%%%%%%%%%%%%%%%%%%%%%%%%%%%%%%%%%%%%%%%
%%%%%%%%%%%%%%%%%%%%%%%%%%%%%%%%%%%%%%%%%%%%%%%%%%%%%%%%%%%%%%%%%%%%%%%%%%%%%%%%%
%%%%%%%%%%%%%%%%%%%%%%%%%%%%%%%%%%%%%%%%%%%%%%%%%%%%%%%%%%%%%%%%%%%%%%%%%%%%%%%%%
\section{The Duhamel Boundary Forcing Operator}\label{boundary}

\subsection{The Duhamel boundary forcing operator associated to the linear KdV equation}\label{section4}
Now we give the properties of the Duhamel boundary forcing operator introduced in \cite{CK,Holmerkdv}, that is
\begin{equation}\label{lk}
\begin{split}
\mathcal{L}g(x,t)&=3\int_0^te^{-(t-t')\partial_x^3}\delta_0(x)\mathcal{I}_{-2/3}g(t')dt'\\
&=3\int_0^t A\left(\frac{x}{(t-t')^{1/3}}\right)\frac{\mathcal{I}_{-2/3}g(t')}{(t-t')^{1/3}}dt',
\end{split}
\end{equation}
defined for all $g\in C_0^{\infty}(\mathbb{R}^+)$ and $A$ denotes the Airy function 
$$A(x)=\frac{1}{2\pi}\int_{\xi}e^{ix\xi}e^{i\xi^3}d\xi.$$

From the definition of $\mathcal{L}$ it follows that
\begin{equation}\label{forcingk}
\begin{cases}
(\partial_t+\partial_x^3)\mathcal{L}g(x,t)=3\delta_0(x)\mathcal{I}_{-\frac{2}{3}}g(t)& \text{for}\quad (x,t)\in \mathbb{R}\times\mathbb{R},\\
\mathcal{L}g(x,0)=0& \text{for}\quad x\in\mathbb{R}.
\end{cases}
\end{equation}

The proofs of the results in this section can be found in \cite{Holmerkdv}.

\begin{lemma}\label{lemacrb1}
	Let $g\in C_0^{\infty}(\mathbb{R}^+)$ and consider a fixed time  $t\in[0,1]$. Then, 
	\begin{enumerate}
		\item[(a)]The functions $\mathcal{L}g(\cdot,t)$ and $\partial_x\mathcal{L}g(\cdot,t)$ are continuous in $x$ for all $x\in\mathbb{R}$;
		\item[(b)] The function $\partial_x^2\mathcal{L}g(x,t)$ is continuous in $x$ for all $x\neq 0$ and has a step discontinuity
		of size $3\mathcal{I}_{\frac{2}{3}}g(t)$ at $x=0$. Also, $\partial_x^2\mathcal{L}g(x,t)$ satisfies the spatial decay bounds
		$$
		|\partial_x^2\mathcal{L}g(x,t)|\leq c_k \|g\|_{H^{k+2}}\langle x\rangle^{-k} \quad \text{for all}\; k\geq 0.
		$$
	\end{enumerate}
\end{lemma}

Since $A(0)=\frac{1}{3\Gamma\big(\frac{2}{3}\big)}$ from  \eqref{lk} we have that $\mathcal{L}g(0,t)=g(t).$
It follows from \eqref{lk} (for details see Lemma 4.2 in \cite{CK}) that the function 
\begin{equation}
v(x,t)=e^{-t\partial_x^3}\phi(x)+\mathcal{L}\big(g-e^{-t\partial_x^3}\phi\big|_{x=0}\big)(x,t),
\end{equation}
where $g\in C_0^{\infty}(\R^+)$ and $\phi \in S(\R)$, solves the linear problem
\begin{equation}\label{linearr}
\begin{cases}
(\partial_t+\partial_x^3)v(x,t)=0& \text{for}\quad (x,t)\in \R^*\times\mathbb{R},\\
v(x,0)=\phi(x)& \text{for}\quad x\in\mathbb{R},\\
v(0,t)=g(t)& \text{for}\quad t\in(0, +\infty),
\end{cases}
\end{equation}
in the sense of distributions.

Now, we consider the second boundary forcing operator, introduced by Holmer \cite{Holmerkdv}, associated to the linear KdV equation:
\begin{equation}\label{secondf}
\mathcal{L}^{-1}g(x,t)=\partial_x\mathcal{L}\mathcal{I}_{\frac13}g(x,t)=3\int_0^tA'\left( \frac{x}{(t-t')^{1/3}}\right)\frac{\mathcal{I}_{-\frac13}g(t')}{(t-t')^{2/3}}dt'.
\end{equation}
From Lemma \ref{lemacrb1}, for all $g\in C_0^{\infty}(\mathbb{R}^+)$ the function $\mathcal{L}^{-1}g(x,t)$ is continuous in $x$ on $x\in\mathbb{R}$; moreover, using that $A'(0)=-\frac{1}{3\Gamma(\frac{1}{3})}$, we get the relation  $\mathcal{L}^{-1}g(0,t)=-g(t).$

Also, from \eqref{secondf} (see \cite{Holmerkdv}) we get that
\begin{equation}
\begin{cases}
(\partial_t+\partial_x^3)\mathcal{L}^{-1}g(x,t)=3\delta_0'(x)\mathcal{I}_{-\frac{1}{3}}g(t)& \text{for}\quad (x,t)\in \mathbb{R}\times\mathbb{R},\\
\mathcal{L}^{-1}g(x,0)=0& \text{for}\quad x\in\mathbb{R},
\end{cases}
\end{equation}
in the sense of distributions.

Now, given regular functions $v_0(x)$, $g(t)$ and $h(t)$, define 
\[ \Bigg[\begin{array}{c}
h_1 \vspace{0.3cm}\\
h_2 \end{array} \Bigg]:=\frac{1}{3}
\Bigg[\begin{array}{cc}
2  & -1 \vspace{0.3cm}\\
-1 & -1 \end{array} \Bigg]
\Bigg[\begin{array}{c}
g-e^{-\cdot\partial_x^3}v_0|_{x=0}\vspace{0.3cm}\\
\mathcal{I}_{\frac{1}{3}}\big(h-\partial_xe^{-\cdot\partial_x^3}v_0|_{x=0}\big)\end{array} \Bigg].\]
Holmer \cite{Holmerkdv} proved that the  following function $v(x,t)=e^{-t\partial_x^3}v_0(x)+\mathcal{L}h_1(x,t)+\mathcal{L}^{-1}h_2(x,t)$ solves the linear problem 
\begin{equation}\label{linearl}
\begin{cases}
(\partial_t+\partial_x^3)v(x,t)=0& \text{for}\quad (x,t)\in \mathbb{R}^*\times\mathbb{R},\\
v(x,0)=v_0(x)& \text{for}\quad x\in\mathbb{R},\\
v(0,t)=g(t)& \text{for}\quad t\in \R ,\\
\lim\limits_{x \rightarrow 0^{-}}\partial_xv(x,t)=h(t)& \text{for}\quad t\in \R,
\end{cases}
\end{equation}
in the sense of distributions.

\subsection{The Duhamel Boundary Forcing Operator Classes associated to linear KdV equation}

To extend our results to a broader range of regularity (see Remark \ref{remark}), we utilize two classes of boundary forcing operators, generalizing the operators $\mathcal{L}$ and $\mathcal{L}^{-1}$ introduced by Holmer \cite{Holmerkdv}.

Let $\lambda\in \mathbb{C}$ with $\text{Re}\,\lambda>-3$ and $g\in C_0^{\infty}(\mathbb{R}^+)$. Define the operators
\begin{equation*}
\mathcal{L}_{-}^{\lambda}g(x,t)=\left[\frac{x_+^{\lambda-1}}{\Gamma(\lambda)}*\mathcal{L}\big(\mathcal{I}_{-\frac{\lambda}{3}}g\big)(\cdot,t)   \right](x)
\end{equation*}
and
\begin{equation*}
\mathcal{L}_{+}^{\lambda}g(x,t)=\left[\frac{x_-^{\lambda-1}}{\Gamma(\lambda)}*\mathcal{L}\big(\mathcal{I}_{-\frac{\lambda}{3}}g\big)(\cdot,t)   \right](x),
\end{equation*}
with $\frac{x_{-}^{\lambda-1}}{\Gamma(\lambda)}=e^{i\pi \lambda}\frac{(-x)_{+}^{\lambda-1}}{\Gamma(\lambda)}$. Then, 
using \eqref{forcingk} we have that
\begin{equation*}
(\partial_t+\partial_x^3)\mathcal{L}_{-}^{\lambda}g(x,t)=3\frac{x_{+}^{\lambda-1}}{\Gamma(\lambda)}\mathcal{I}_{-\frac{2}{3}-\frac{\lambda}{3}}g(t)
\end{equation*}
and
\begin{equation}\label{forcingk-lambda}
(\partial_t+\partial_x^3)\mathcal{L}_{+}^{\lambda}g(x,t)=3\frac{x_{-}^{\lambda-1}}{\Gamma(\lambda)}\mathcal{I}_{-\frac{2}{3}-\frac{\lambda}{3}}g(t).
\end{equation}

The following lemmas state properties of the operators classes $\mathcal{L}_{\pm}^{\lambda}$. For the proofs, we refer the reader to Lemmas 3.1, 3.2 and 5.8 of \cite{Holmerkdv}.

\begin{lemma}[\textbf{Spatial continuity and decay properties for} $\boldsymbol{\mathcal{L}_{\pm}^{\lambda}g(x,t)}$]\label{holmer1}
	Let $g\in C_0^{\infty}(\mathbb{R}^+)$. Then, we have
	\begin{equation*}
	\mathcal{L}_{\pm}^{\lambda-2}g=\partial_x^2\mathcal{L}_{\pm}^{\lambda}\mathcal{I}_{\frac{2}{3}}g,\quad \mathcal{L}_{\pm}^{\lambda-1}g=\partial_x\mathcal{L}_{\pm}^{\lambda}\mathcal{I}_{\frac{1}{3}}g\quad \text{and}\quad \mathcal{L}_{\pm}^{0}g=\mathcal{L}g.
	\end{equation*}
	Also, $\mathcal{L}_{\pm}^{-2}g(x,t)$ has a step discontinuity of size $3g(t)$ at $x=0$, otherwise for $x\neq 0$, $\mathcal{L}_{ \pm}^{-2}g(x,t)$ is continuous in $x$. For $\lambda>-2$, $\mathcal{L}_{\pm}^{\lambda}g(x,t)$ is continuous in $x$ for all $x\in\mathbb{R}$.
\end{lemma}

\begin{lemma}[\textbf{Values of} $\boldsymbol{\mathcal{L}_{\pm}^{\lambda}g(x,t)}$ \textbf{at} $\boldsymbol{x=0}$]\label{holmer2}
	For $\emph{Re}\,\lambda>-2$ and $g\in C_0^{\infty}(\R^+)$ we have 
	\begin{align*}
	&\mathcal{L}_{-}^{\lambda}g(0,t)=2\sin \left(\frac{\pi}{3}\lambda+\frac{\pi}{6}\right)g(t)\\ 
	\intertext{and}
	&\mathcal{L}_{+}^{\lambda}g(0,t)=e^{i\pi\lambda}g(t).
	\end{align*}
\end{lemma}

		\begin{lemma}[Lemma 5.8 of \cite{Holmerkdv}]
			\label{lem:holmer-5.8}
			Let $s \in \mathbb{R}$ and let $\theta \in C_0^\infty(\mathbb{R})$ be a cutoff function. Then
			\begin{enumerate}
				\item[(a)] \textbf{(Space traces)} If $s-\frac{5}{2} < \lambda < s+\frac{1}{2}$, $\lambda < \frac{1}{2}$, and $f$ has compact support in $[0,\infty)$, then (with a constant depending on the support of $f$)
				\[
				\left\|\mathcal{L}_{\pm}^{\lambda}f(x,t)\right\|_{C(\mathbb{R}_t;H_x^s)}
				\le C \|f\|_{H_0^{\frac{s+1}{3}}(\mathbb{R}^+)}.
				\]
				
				\item[(b)] \textbf{(Time traces)} If $-2 < \lambda < 1$, then
				\[
				\left\|
				\theta(t)\mathcal{L}_{\pm}^{\lambda}f(x,t)
				\right\|_{C(\mathbb{R}_x;H_0^{\frac{s+1}{3}}(\mathbb{R}^+_t))}
				\le C \|f\|_{H_0^{\frac{s+1}{3}}(\mathbb{R}^+)}.
				\]
				
				\item[(c)] \textbf{(Derivative time traces)} If $-1 < \lambda < 2$, then
				\[
				\left\|
				\theta(t)\partial_x \mathcal{L}_{\pm}^{\lambda}f(x,t)
				\right\|_{C(\mathbb{R}_x;H_0^{\frac{s}{3}}(\mathbb{R}^+_t))}
				\le C \|f\|_{H_0^{\frac{s+1}{3}}(\mathbb{R}^+)}.
				\]
			\end{enumerate}
		\end{lemma}
		\begin{remark}\label{remark} The range of regularity $s$ for which the estimates of Lemma \ref{lem:holmer-5.8} hold varies depending on the index $\lambda$. An important point is that, for each given $s$, we will choose an appropriate $\lambda$. For example, when $\lambda = 0$, the Bourgain space estimates are valid only for $-1/2 < s \leq 1$. This dependence on $\lambda$ is one of the reasons why we must consider the entire family of operators, rather than focusing solely on $\mathcal{L}$. We also note that, by analyzing Lemma \ref{lem:holmer-5.8}, the values of $s$ for which there exists an appropriate $\lambda$ such that all claims of this lemma hold satisfy $s<\frac{3}{2}$.
\end{remark}

\subsection{Boundary Operator Estimate in $X^{s,b}$ with $b > 1/2$}\label{subsec:b12}

We begin with a fundamental auxiliary lemma.
	
\begin{lemma}[Weighted Convolution Lemma]
	\label{lem:weighted-convolution}
	Let \(0 \leq \beta_1, \beta_2 < \frac{1}{2}\) with \(\beta_1 + \beta_2 > \frac{1}{2}\). Then there exists a positive constant \(c = c(\beta_1, \beta_2)\) such that, for any \(\alpha, \beta \in \mathbb{R}\),
	\begin{equation}
		\int_{\mathbb{R}} \frac{dy}{\langle y-\alpha\rangle^{2\beta_1}\langle y-\beta\rangle^{2\beta_2}}
		\leq \frac{c}{\langle \alpha-\beta\rangle^{2\beta_1+2\beta_2-1}}.
		\label{eq:weighted-convolution}
	\end{equation}
\end{lemma}

\begin{proof}
	This is Lemma 4.2 of \cite{GVT}: for $0\le a_-\le a_+$ with $a_++a_->\tfrac12$ and all $s\in\R$,
	\[
	\int_{\R}\langle y-s\rangle^{-2a_+}\langle y+s\rangle^{-2a_-}\,dy\le C\,\langle s\rangle^{-2a_-+[1-2a_+]_+},
	\]
	and $[1-2a_+]_+=1-2a_+$ when $a_+<\tfrac12$. Estimate \eqref{eq:weighted-convolution} follows by taking
	$a_+=\max\{\beta_1,\beta_2\}$, $a_-=\min\{\beta_1,\beta_2\}$, translating $y\mapsto y+\tfrac{\alpha+\beta}{2}$, so that
	$s=\pm\tfrac{\alpha-\beta}{2}$, and using $\langle s\rangle\simeq\langle\alpha-\beta\rangle$. The particular case
	$\beta_1=\beta_2$ is Lemma 5.12 of \cite{Holmerkdv}.
\end{proof}

The next lemma is the principal part of our linear contribution. It establishes that Holmer's boundary forcing operator can be estimated in the Bourgain space $X^{s,b}$ with $b = 1/2 + \varepsilon > 1/2$, at the cost of a loss of order $\varepsilon$ in the time regularity of the boundary datum (equivalently, $3\varepsilon$ in the scale of spatial regularity).

\begin{lemma}[Boundary operator estimate for $b > 1/2$]\label{lem:boundary-bourgain-b12}Let $s,\lambda \in \mathbb{R}$ and $b = \frac{1}{2} + \varepsilon$, with $\varepsilon > 0$ sufficiently small, satisfying the conditions:

\begin{equation}\label{eq:cond-epsilon-lambda}
s - 1 + 3\varepsilon < \lambda < s + \frac{1}{2}, \qquad -1<\lambda < \frac{1}{2}
\end{equation}Then, for the operator $\mathcal{L}_{\pm}^{\lambda}$, the following estimate holds
\begin{equation}\|\theta(t)\mathcal{L}_{\pm}^\lambda f(x,t)\|_{X^{s,b}} \leq C \|f\|_{H^{\frac{s+1}{3}+\varepsilon}},\label{eq:boundary-bourgain-b12}\end{equation}where $\theta(t)$ is a smooth cutoff function with compact support, and the constant $C > 0$ depends only on $s$, $\lambda$, and $\varepsilon$.\end{lemma}

\begin{proof}The proof follows the structure of the proof of Lemma 5.8(d) of Holmer \cite{Holmerkdv}, which is carried out there for $-1<\lambda<\tfrac12$, with the crucial adaptation for the case $b > 1/2$. Therefore, here we only prove the part where the arguments differ from \cite{Holmerkdv}.
 
 The analysis of the high modulation terms (denoted $u_1$ and $u_{2,2}$ in the notation of \cite{Holmerkdv}) remains unchanged, as they do not critically depend on the upper bound of $b$. The only component that requires adaptation is the low modulation term in the vicinity of the resonance curve, denoted by $u_{2,1}$, which is defined by the following formula:
 \begin{equation}
 \hat{u}_{2,1}(\xi, t) := (\xi - i0)^{-\lambda} \int_{\tau} \frac{e^{it\tau}}{\tau - \xi^3} (1 - \psi(\tau - \xi^3)) (\tau - i0)^{\frac{\lambda}{3} + \frac{2}{3}} \hat{f}(\tau) \, d\tau.
\end{equation}
For $b = \frac{1}{2} + \varepsilon$, by the definition of the space $X^{s,b}$ and arguing as in \cite{Holmerkdv}, we have that
\begin{equation}
	\|u_{2,1}\|_{X^{s,b}}^2 \lesssim
	\int_{\mathbb{R}} |\tau|^{\frac{2\lambda}{3}+\frac{4}{3}} |\widehat{f}(\tau)|^2
	\left( \int_{\mathbb{R}} \frac{|\xi|^{-2\lambda}\langle \xi \rangle^{2s}}{\langle \tau-\xi^3 \rangle^{1-2\varepsilon}}\, d\xi \right) d\tau.
	\label{eq:u21-b12}
\end{equation}

Now, we estimate the inner integral in $\xi$ by separating the regions of low and high spatial frequency.

\textbf{Low frequency region:} $\vert{}\xi\vert{} \leq 1$. In this case we have that $\langle \xi \rangle^{2s} \sim 1$ and $\langle\tau\rangle\lesssim \langle \xi^3\rangle\langle \tau-\xi^3 \rangle$. It follows that,
\begin{align}
			\int_{|\xi|\leq 1} \frac{|\xi|^{-2\lambda}\langle \xi \rangle^{2s}}{\langle \tau-\xi^3 \rangle^{1-2\varepsilon}}\, d\xi
			&\lesssim 
			\int_{|\xi|\leq 1} \frac{|\xi|^{-2\lambda}\langle \xi^3\rangle^{1-2\varepsilon}}{\langle \tau\rangle^{1-2\varepsilon}}\, d\xi
			\nonumber \\
			&\lesssim \langle\tau\rangle^{-1+2\varepsilon} \int_{|\xi|\leq 1} |\xi|^{-2\lambda}\, d\xi
			\nonumber \\
			&\lesssim \langle\tau\rangle^{-1+2\varepsilon},
			\label{eq:u21-small-xi}
		\end{align}
where we have used that $\lambda < 1/2$.

\textbf{High frequency region:} $\vert{}\xi\vert{} > 1$. Here, $\vert{}\xi\vert{} \simeq \langle \xi \rangle$. By performing the change of variables $\eta = \xi^3$, we obtain
\begin{align}
	\int_{|\xi|>1} \frac{|\xi|^{-2\lambda}\langle \xi \rangle^{2s}}{\langle \tau-\xi^3 \rangle^{1-2\varepsilon}}\, d\xi
	&\lesssim
	\int_{|\eta|>1} \frac{\langle \eta \rangle^{\frac{2}{3}(s-\lambda-1)}}{\langle \tau-\eta \rangle^{1-2\varepsilon}}\, d\eta \nonumber \\
	&\leq
	\int_{\mathbb{R}} \frac{1}{\langle \eta \rangle^{\frac{2}{3}(\lambda-s+1)} \langle \tau-\eta \rangle^{1-2\varepsilon}}\, d\eta.
	\label{eq:u21-large-xi}
\end{align}

We apply Lemma \ref{lem:weighted-convolution} for
$\beta_1 = \frac{1}{3}(\lambda-s+1)$ and  $\beta_2 = \frac{1}{2} - \varepsilon.$
The hypotheses of the lemma are verified precisely by the conditions \eqref{eq:cond-epsilon-lambda}:
\begin{itemize}
	\item $0 \leq \beta_1 < \frac{1}{2}$, since $s-1 \leq \lambda < s+\frac{1}{2}$;
	\item $0 < \beta_2 < \frac{1}{2}$, since $0 < \varepsilon < 1/2$;
	\item $\beta_1 + \beta_2 > \frac{1}{2}$, which is equivalent to $\lambda > s-1+3\varepsilon$.
\end{itemize}
Therefore,
\begin{equation}
	\int_{|\xi|>1} \frac{|\xi|^{-2\lambda}\langle \xi \rangle^{2s}}{\langle \tau-\xi^3 \rangle^{1-2\varepsilon}}\, d\xi
	\lesssim
	\langle \tau \rangle^{-(2\beta_1+2\beta_2-1)}
	=
	\langle \tau \rangle^{-\frac{2}{3}(\lambda-s+1)+2\varepsilon}.
	\label{eq:u21-convolution-result}
\end{equation}

Combining \eqref{eq:u21-small-xi} and \eqref{eq:u21-convolution-result}, we obtain the global estimate for the inner integral:
\begin{equation}
	\int_{\mathbb{R}} \frac{|\xi|^{-2\lambda}\langle \xi \rangle^{2s}}{\langle \tau-\xi^3 \rangle^{1-2\varepsilon}}\, d\xi
	\lesssim
	\langle \tau \rangle^{-\frac{2}{3}(\lambda-s+1)+2\varepsilon}.
	\label{eq:u21-full-estimate}
\end{equation}

Substituting \eqref{eq:u21-full-estimate} into \eqref{eq:u21-b12}, we have
\begin{align}
			\|u_{2,1}\|_{X^{s,b}}^2
			&\lesssim
			\int_{\mathbb{R}} |\tau|^{\frac{2\lambda}{3}+\frac{4}{3}}
			\left(
			\langle \tau\rangle^{-1+2\varepsilon}+
			\langle \tau \rangle^{-\frac{2}{3}(\lambda-s+1)+2\varepsilon}\right)
			|\widehat{f}(\tau)|^2\, d\tau \nonumber \\
			&=
			\int_{\mathbb{R}} \langle \tau \rangle^{\frac{2(\lambda+2)}{3}-1+2\varepsilon}
			|\widehat{f}(\tau)|^2\, d\tau
			+\int_{\mathbb{R}} \langle \tau \rangle^{\frac{2(s+1)}{3}+2\varepsilon}
			|\widehat{f}(\tau)|^2\, d\tau
			\nonumber \\&\leq
			\|f\|_{H^{\frac{s+1}{3}+ \varepsilon}}^2,
			\label{eq:u21-final-b12}
		\end{align}
		where in the last inequality we have used $\lambda<s+\frac12$.
Taking the square root, we obtain the desired estimate \eqref{eq:boundary-bourgain-b12}. 

We emphasize that the other terms not treated here are controlled exactly as in \cite{Holmerkdv}, with the same constants, completing the proof.
\end{proof}	
		
%%%%%%%%%%%%%%%%%%%%%%%
\section{Nonlinear estimates}\label{sec:nonlinear}

Throughout this section $b=\tfrac12+\varepsilon$ with $\varepsilon>0$ small and
$b'\in(-\tfrac12,0)$. We define the Duhamel operator
\[
\mathcal{D} F(x,t) = \int_0^t W_\R(t-t') F(\cdot,t')dt',
\]
and we fix the region of space-time frequencies
\begin{equation}\label{eq:regionR}
R:=\Big\{(\xi,\tau)\in\R^2:\ |\tau|\ge 1,\ \ |\xi|^3\le \tfrac12|\tau|\Big\}.
\end{equation}
On the region $R$ one has $\tfrac12|\tau|\le|\tau-\xi^3|\le\tfrac32|\tau|$, hence
\begin{equation}\label{eq:regionR-equiv}
\langle\tau-\xi^3\rangle\simeq\langle\tau\rangle\qquad\text{on } R .
\end{equation}
For $\sigma\in\R$ and $F$ with $\widehat F\in L^1_{\rm loc}$ we introduce the
\emph{correction functional}
\begin{equation}\label{eq:correction-functional}
\mathcal C_\sigma(F):=\Big\|\int_{\R}\chi_R(\xi,\tau)\,\langle\tau\rangle^{\frac{\sigma-2}{3}}\,|\widehat F(\xi,\tau)|\,d\xi\Big\|_{L^2_\tau},
\end{equation}
where $\chi_R$ is the characteristic function of $R$.

\subsection{Estimates for the Duhamel operator}

\begin{lemma}\label{lem:duhamel-holmer}
	Let $b=\tfrac12+\varepsilon$, $b' \in (-\tfrac12, 0)$, and let $\theta \in C_0^\infty(\mathbb{R})$ be a time cutoff function. Then:
	\begin{enumerate}
		\item[(a)] \textbf{(Spatial traces)} For every $s\in\R$,
		\[
		\left\| \theta(t) \mathcal{D} F \right\|_{C(\mathbb{R}_t; H_x^s)} \leq C \| F \|_{X^{s,b'}}.
		\]
		\item[(b)] \textbf{(Time traces)} If $-1\le s\le 2+3b'$, then
		\[
		\left\| \theta(t) \mathcal{D} F \right\|_{C(\mathbb{R}_x; H_t^{\frac{s+1}{3}})} \leq C \| F \|_{X^{s,b'}},
		\]
		while for every $s\ge-1$,
		\[
		\left\| \theta(t) \mathcal{D} F \right\|_{C(\mathbb{R}_x; H_t^{\frac{s+1}{3}})} \leq C\Big( \| F \|_{X^{s,b'}}+\mathcal C_{s}(F)\Big).
		\]
		If moreover $s<\tfrac72$, the same bounds hold for the
		$C(\R_x;H_0^{\frac{s+1}{3}}(\R^+_t))$ norm of the restriction to $t>0$.
		\item[(c)] \textbf{(Time traces of the spatial derivative)} If $0 \leq s \leq \tfrac{3}{2}$, then
		\[
		\left\| \theta(t) \partial_x \mathcal{D} F \right\|_{C(\mathbb{R}_x; H_t^{s/3})} \leq C \| F \|_{X^{s,b'}},
		\]
		and the same bound holds for the $C(\R_x;H_0^{s/3}(\R^+_t))$ norm of the restriction to $t>0$.
		\item[(d)] \textbf{(Bourgain space estimate)} For every $s\in\R$,
		\[
		\left\| \theta(t) \mathcal{D} F \right\|_{X^{s,b}} \leq C \| F \|_{X^{s,b-1}}.
		\]
	\end{enumerate}
\end{lemma}

\begin{proof}
(a) and (c) can be found in \cite{Holmerkdv}. The first estimate in (b) was obtained in
\cite[Proposition~3.9]{Compaan2020}, written in our conventions (the
exponent denoted $b'\in(0,\tfrac12)$ there is our $-b'$, so the threshold
$s\le 2-3b'$ of \cite{Compaan2020} reads $s\le 2+3b'$ here); Holmer's Lemma 5.6(b) states the
same estimate for $-1\le s\le\tfrac12$.
The second bound in (b) is also \cite[Proposition~3.9]{Compaan2020}: the only
place where the restriction $s\le 2+3b'$ enters the proof is the bound
$\sup_\tau\langle\tau\rangle^{\frac{s+1}{3}}\|\langle\tau-\xi^3\rangle^{-b'-1}\langle\xi\rangle^{-s}\|_{L^2_\xi}<\infty$,
which fails for larger $s$ exactly on the region $R$; keeping that term as it
is produces $\mathcal C_s(F)$, where \eqref{eq:regionR-equiv} allows us to
replace $\langle\tau-\xi^3\rangle^{\frac{s-2}{3}}$ by
$\langle\tau\rangle^{\frac{s-2}{3}}$.  Finally, (d) can be found in
 \cite[Lemma~2.12]{Tao} or \cite[Lemma~3.3]{Compaan2020}.
\end{proof}

\begin{remark}\label{rem:why-correction}
In the fixed point argument of Section~\ref{sec:proof}, Lemma~\ref{lem:duhamel-holmer}(b)
is applied with $F=\partial_x(u^5)$ at spatial regularity $s+\alpha+3\varepsilon$,
and $b'=b-1=-\tfrac12+\varepsilon$, so that $2+3b'=\tfrac12+3\varepsilon$. Hence
the correction functional is needed exactly when $s+\alpha>\tfrac12$. The
functional $\mathcal C_\sigma$ only sees the region $R$, where the modulation
$\langle\tau-\xi^3\rangle$ is comparable to $\langle\tau\rangle$ and the weight
$\langle\tau\rangle^{\frac{\sigma-2}{3}}$ is a negative power of $\tau$ (for
$\sigma<2$); this is why it can be estimated by elementary means
(Proposition~\ref{prop:correction-quintic}). It is also dominated by Holmer's
$Y^{s,b}$ norm, $\|\langle\tau\rangle^{s/3}\langle\tau-\xi^3\rangle^{b'}\widehat F\|_{L^2}$,
but the latter requires control on the whole frequency plane, which we do not pursue here.
\end{remark}

\subsection{Nonlinear smoothing in $X^{s,b}$}
\label{subsec:smoothing-x}

The following estimate is due to Correia and Leite \cite{Correia2025}. We state
it in the multilinear form, without the Duhamel integral, which is the form in
which it is proved there through frequency-restricted estimates (see also
\cite[Lemmas~1 and 2]{Correia2024}); the Duhamel form follows from it and
Lemma~\ref{lem:duhamel-holmer}(d). More precisely,
\cite[Proposition~3.1]{Correia2025} gives, for $s>0$ and $\alpha<\min\{4s,1\}$,
the frequency-restricted estimates for the quintic nonlinearity with a bound
$M^{\beta}$ for some $\beta=\beta(s,\alpha)<1$, and
\cite[Lemma~2]{Correia2024} (see \cite[Lemma~1.9]{Correia2025}) then yields the
multilinear estimate for every $b>\tfrac12$ and every $b''\in(-\tfrac12,0)$ with
$\beta<-2b''$. This is the origin of the constant $\delta_0$ below.

\begin{proposition}[Nonlinear smoothing in $X^{s,b}$ for the quintic nonlinearity]
	\label{teo:smoothing-x}
	Let $s>0$ and $0<\alpha<\alpha_X(s):=\min\{4s,1\}$. There exists
	$\delta_0=\delta_0(s,\alpha)>0$ such that, for $b=\tfrac12+\varepsilon$ and
	$b''=b-1+\delta$ with $0<\varepsilon,\delta\le\delta_0$, and for all
	$u_1,\dots,u_5\in X^{s,b}$ with compact support in time,
	\begin{equation}
		\big\| \partial_x (u_1u_2u_3u_4u_5)\big\|_{X^{s+\alpha, b''}}
		\leq C \prod_{j=1}^5\|u_j\|_{X^{s,b}},
		\label{eq:smoothing-x-quintica}
	\end{equation}
	with $C=C(s,\alpha,\varepsilon,\delta)$. Consequently, by Lemma~\ref{lem:duhamel-holmer}(d),
	\begin{equation}
		\big\| \theta(t)\,\mathcal D\,\partial_x (u_1u_2u_3u_4u_5)\big\|_{X^{s+\alpha, b}}
		\leq C \prod_{j=1}^5\|u_j\|_{X^{s,b}} .
		\label{eq:smoothing-x-duhamel}
	\end{equation}
\end{proposition}

\subsection{The correction term}
\label{subsec:correction}

We now estimate the correction term $\mathcal C_\sigma$ of the quintic
nonlinearity.

\begin{lemma}[Embeddings of $X^{\sigma,b}$]\label{lem:strichartz-interp}
Let $b>\tfrac12$ and $s_1>\tfrac12$. Then
\begin{enumerate}
\item[(i)] $\|V\|_{L^8_{x,t}}\lesssim\|V\|_{X^{0,b}}$;
\item[(ii)] $\|V\|_{L^\infty_{x,t}}\lesssim\|V\|_{X^{s_1,b}}$;
\item[(iii)] for $0\le\sigma\le s_1$,
\[
\|V\|_{L^{p(\sigma)}_{x,t}}\lesssim\|V\|_{X^{\sigma,b}},\qquad
\frac{1}{p(\sigma)}=\frac18\Big(1-\frac{\sigma}{s_1}\Big).
\]
\end{enumerate}
The implicit constants depend only on $b,s_1$ and $\sigma$.
\end{lemma}

\begin{proof}
(i) is the Strichartz estimate $\|W_\R(t)\phi\|_{L^8_{x,t}}\lesssim\|\phi\|_{L^2}$
of \cite{KPV} (it is the pair $(q,p)=(8,8)$ of the abstract Strichartz theorem
\cite[Theorem~1.2]{KT}).
(ii) follows from Fourier inversion and Cauchy--Schwarz:
\[
\|V\|_{L^\infty_{x,t}}\le\|\widehat V\|_{L^1_{\xi,\tau}}
\le\Big(\iint\langle\xi\rangle^{-2s_1}\langle\tau-\xi^3\rangle^{-2b}\,d\tau\,d\xi\Big)^{1/2}\|V\|_{X^{s_1,b}},
\]
and the integral is finite since $2b>1$ and $2s_1>1$.
(iii) By complex interpolation between (i) and (ii). On the Fourier side
$X^{\sigma,b}$ is the weighted space $L^2(\langle\xi\rangle^{2\sigma}\langle\tau-\xi^3\rangle^{2b}d\xi d\tau)$,
and by the Stein-Weiss theorem \cite[Theorem~5.4.1]{BL}, \cite{SW},
$[X^{0,b},X^{s_1,b}]_{\vartheta}=X^{\vartheta s_1,b}$, while
$[L^8,L^\infty]_\vartheta=L^{p}$ with $\frac1p=\frac{1-\vartheta}{8}$
\cite[Theorem~5.1.1]{BL}. Finally, taking $\vartheta=\sigma/s_1$ gives (iii).
\end{proof}

\begin{lemma}[Time localization in $X^{s,b}$, $b>\tfrac12$]\label{lem:time-loc}
Let $\tfrac12<b<1$, $s\in\R$ and $0<T\le1$. Then
\[
\|\psi_T f\|_{X^{s,b}}\lesssim T^{\frac12-b}\|f\|_{X^{s,b}} .
\]
\end{lemma}

\begin{proof}
See \cite{Ginibre}.
\end{proof}

\begin{lemma}[Low frequencies]\label{lem:low-freq}
Let $0\le\sigma\le2$, $b'\in(-\tfrac12,0)$ and $\Lambda\ge1$. Then
\[
\Big\|\int_{\R}\chi_R(\xi,\tau)\,\langle\tau\rangle^{\frac{\sigma-2}{3}}\,|\widehat F(\xi,\tau)|\,d\xi\Big\|_{L^2(\{|\tau|\le\Lambda\})}
\lesssim\Lambda^{\frac16-b'}\,\|F\|_{X^{\sigma,b'}} .
\]
\end{lemma}

\begin{proof}
On $R\cap\{|\tau|\le\Lambda\}$ we have $|\xi|\le\Lambda^{1/3}$ and
$\langle\tau-\xi^3\rangle\le 1+\tfrac32\Lambda\le\tfrac52\Lambda$; moreover
$\langle\tau\rangle^{\frac{\sigma-2}{3}}\le1$. By Cauchy--Schwarz in $\xi$,
\[
\begin{split}
\int\chi_R\langle\tau\rangle^{\frac{\sigma-2}{3}}|\widehat F|\,d\xi
&\le\Big\|\chi_{\{|\xi|\le\Lambda^{1/3}\}}\langle\xi\rangle^{-\sigma}\langle\tau-\xi^3\rangle^{-b'}\Big\|_{L^2_\xi}
\Big\|\langle\xi\rangle^{\sigma}\langle\tau-\xi^3\rangle^{b'}\widehat F(\cdot,\tau)\Big\|_{L^2_\xi}\\
&\lesssim\Lambda^{\frac16}\Lambda^{-b'}\Big\|\langle\xi\rangle^{\sigma}\langle\tau-\xi^3\rangle^{b'}\widehat F(\cdot,\tau)\Big\|_{L^2_\xi},
\end{split}
\]
and taking the $L^2_\tau$ norm gives the claim.
\end{proof}

\begin{proposition}[Correction term for the quintic nonlinearity]
\label{prop:correction-quintic}
Let $b>\tfrac12$, $\tfrac1{10}<s<\tfrac32$ and $0<a<\min\{4s,\tfrac12\}$. There
exist $\kappa=\kappa(s,a)>0$ and $C=C(s,a,b)$ such that, for all
$u_1,\dots,u_5\in X^{s,b}$, $N:=\partial_x(u_1u_2u_3u_4u_5)$ and all $\Lambda\ge1$,
\begin{equation}\label{eq:correction-quintic}
\Big\|\int_{\R}\chi_R(\xi,\tau)\,\langle\tau\rangle^{\frac{s+a-2}{3}}\,|\widehat N(\xi,\tau)|\,d\xi\Big\|_{L^2(\{|\tau|\ge\Lambda\})}
\le C\,\Lambda^{-\kappa}\prod_{j=1}^5\|u_j\|_{X^{s,b}} .
\end{equation}
In particular ($\Lambda=1$), $\mathcal C_{s+a}(N)\le C\prod_{j=1}^5\|u_j\|_{X^{s,b}}$.
Moreover $\kappa$ can be chosen nonincreasing in $a$ and nondecreasing in $s$.
\end{proposition}

\begin{proof}
 Write $\Lambda_N(\tau):=\int_{\R}\chi_R(\xi,\tau)\,\langle\tau\rangle^{\frac{s+a-2}{3}}\,|\widehat N(\xi,\tau)|\,d\xi$. By duality, we need to estimate
$\sup\int_{|\tau|\ge\Lambda}\Lambda_N(\tau)h(\tau)\,d\tau$ over $h\in L^2_\tau$,
$h\ge0$, $\|h\|_{L^2}=1$. Since
$\widehat N(\xi,\tau)=i\xi\,\widehat{u_1\cdots u_5}(\xi,\tau)$ and
\[
\widehat{u_1\cdots u_5}(\xi,\tau)=c\int_{\Gamma(\xi,\tau)}\prod_{j=1}^5\widehat{u_j}(\xi_j,\tau_j),
\qquad
\Gamma(\xi,\tau)=\Big\{\textstyle\sum_j\xi_j=\xi,\ \sum_j\tau_j=\tau\Big\},
\]
we have $|\widehat N(\xi,\tau)|\le c\,|\xi|\int_{\Gamma(\xi,\tau)}\prod_j|\widehat{u_j}(\xi_j,\tau_j)|$.
Set
\[
f_j(\xi,\tau):=\langle\xi\rangle^{s}\langle\tau-\xi^3\rangle^{b}\,|\widehat{u_j}(\xi,\tau)|\ \ge0,
\qquad \|f_j\|_{L^2_{\xi,\tau}}=\|u_j\|_{X^{s,b}},
\]
so that $|\widehat{u_j}|=f_j\langle\xi\rangle^{-s}\langle\tau-\xi^3\rangle^{-b}$. For
$\sigma\ge0$ define $V_j^{\sigma}$ by
\[
\widehat{V_j^{\sigma}}:=f_j\,\langle\xi\rangle^{-\sigma}\langle\tau-\xi^3\rangle^{-b}\ \ge0,
\qquad\text{so that}\qquad \|V_j^{\sigma}\|_{X^{\sigma,b}}=\|u_j\|_{X^{s,b}} .
\]

 For $k=1,\dots,5$ let
$A_k:=\{(\xi_1,\dots,\xi_5):\ |\xi_k|=\max_j|\xi_j|\}$, so that
$\R^5=\bigcup_kA_k$. On $\Gamma(\xi,\tau)$ we have
$\langle\xi\rangle\le 1+\sum_j|\xi_j|\le\sum_j\langle\xi_j\rangle\le 5\max_j\langle\xi_j\rangle$;
hence, on $A_k$ and for any $0\le\ell\le s$ and $0\le\sigma\le s$,
\[
\prod_{j=1}^5\langle\xi_j\rangle^{-s}
\le\langle\xi_k\rangle^{-\ell}\,\langle\xi_k\rangle^{-(s-\ell)}\prod_{j\ne k}\langle\xi_j\rangle^{-\sigma}
\le 5^{\,s-\ell}\,\langle\xi\rangle^{-(s-\ell)}\,\langle\xi_k\rangle^{-\ell}\prod_{j\ne k}\langle\xi_j\rangle^{-\sigma}.
\]
Summing over $k$ and dropping the indicator of $A_k$ (the right-hand side is nonnegative),
\begin{equation}\label{eq:weights-distributed}
\prod_{j=1}^5\langle\xi_j\rangle^{-s}
\le 5^{\,s}\,\langle\xi\rangle^{-(s-\ell)}\sum_{k=1}^5\langle\xi_k\rangle^{-\ell}\prod_{j\ne k}\langle\xi_j\rangle^{-\sigma}
\qquad\text{on }\Gamma(\xi,\tau).
\end{equation}
Consequently, with $r:=s-\ell\ge0$ and
$G_k:=V_k^{\ell}\prod_{j\ne k}V_j^{\sigma}$,
\begin{equation}\label{eq:N-majorant}
|\widehat N(\xi,\tau)|
\le c\,5^{s}\,|\xi|\langle\xi\rangle^{-r}\sum_{k=1}^5\int_{\Gamma(\xi,\tau)}\widehat{V_k^{\ell}}(\xi_k,\tau_k)\prod_{j\ne k}\widehat{V_j^{\sigma}}(\xi_j,\tau_j)
= 5^{s}\,|\xi|\langle\xi\rangle^{-r}\sum_{k=1}^5\widehat{G_k}(\xi,\tau),
\end{equation}
where we used that all $\widehat{V_j^{\cdot}}$ are nonnegative, so that the
convolution integral is exactly $c^{-1}\widehat{G_k}$.

Now, insert
\eqref{eq:N-majorant} into $\int_{|\tau|\ge\Lambda}\Lambda_N h$. For fixed $\tau$, by Cauchy--Schwarz
in $\xi$,
\[
\int_\R\chi_R(\xi,\tau)|\xi|\langle\xi\rangle^{-r}\,\widehat{G_k}(\xi,\tau)\,d\xi
\le\big\|\chi_R(\cdot,\tau)\,|\xi|\langle\xi\rangle^{-r}\big\|_{L^2_\xi}\,\big\|\widehat{G_k}(\cdot,\tau)\big\|_{L^2_\xi}.
\]
Define
\[
K(\tau):=\langle\tau\rangle^{\frac{s+a-2}{3}}\,\big\|\chi_R(\cdot,\tau)\,|\xi|\langle\xi\rangle^{-r}\big\|_{L^2_\xi}.
\]
Then, by Cauchy--Schwarz in $\tau$ and Plancherel,
\begin{equation}\label{eq:after-CS}
\begin{split}
\int_{|\tau|\ge\Lambda}\Lambda_N(\tau)h(\tau)\,d\tau
&\le 5^{s}\sum_{k=1}^5\int_{|\tau|\ge\Lambda} K(\tau)\,h(\tau)\,\big\|\widehat{G_k}(\cdot,\tau)\big\|_{L^2_\xi}\,d\tau\\
&\le 5^{s}\,\sup_{|\tau|\ge\Lambda}K(\tau)\,\|h\|_{L^2_\tau}\sum_{k=1}^5\|G_k\|_{L^2_{x,t}} .
\end{split}
\end{equation}

 Since $r=s-\ell\le s<\tfrac32$ we have $2-2r>-1$,
and for $|\tau|\ge1$,
\[
\big\|\chi_R(\cdot,\tau)|\xi|\langle\xi\rangle^{-r}\big\|_{L^2_\xi}^2
=\int_{|\xi|^3\le|\tau|/2}|\xi|^2\langle\xi\rangle^{-2r}\,d\xi
\le\int_{|\xi|\le|\tau|^{1/3}}\langle\xi\rangle^{2-2r}\,d\xi
\lesssim\langle\tau\rangle^{\frac{3-2r}{3}} .
\]
Hence
\[
K(\tau)\lesssim\langle\tau\rangle^{\frac{s+a-2}{3}+\frac{3-2r}{6}}
=\langle\tau\rangle^{-\kappa},\qquad \kappa:=\frac{1-2a-2\ell}{6},
\]
so that $\sup_{|\tau|\ge\Lambda}K(\tau)\lesssim\Lambda^{-\kappa}$ as soon as $\kappa>0$, i.e.\ $a<\tfrac12-\ell$.

 Let $s_1:=\tfrac12+\eta$ with
$\eta>0$ to be fixed, and let $p(\cdot)$ be as in
Lemma~\ref{lem:strichartz-interp}(iii). By H\"older's inequality and
Lemma~\ref{lem:strichartz-interp}(iii),
\begin{equation}\label{eq:holder-Gk}
\|G_k\|_{L^2_{x,t}}\le\|V_k^{\ell}\|_{L^{p(\ell)}_{x,t}}\prod_{j\ne k}\|V_j^{\sigma}\|_{L^{p(\sigma)}_{x,t}}
\lesssim\|V_k^{\ell}\|_{X^{\ell,b}}\prod_{j\ne k}\|V_j^{\sigma}\|_{X^{\sigma,b}}
=\prod_{j=1}^5\|u_j\|_{X^{s,b}},
\end{equation}
provided $0\le\ell,\sigma\le\min\{s,s_1\}$ and the H\"older condition
\begin{equation}\label{eq:holder-cond}
\frac{1}{p(\ell)}+\frac{4}{p(\sigma)}=\frac18\Big(5-\frac{\ell+4\sigma}{s_1}\Big)=\frac12,
\qquad\text{i.e.}\qquad \ell+4\sigma=s_1 ,
\end{equation}
holds.

 We are given $\tfrac1{10}<s<\tfrac32$ and
$0<a<\min\{4s,\tfrac12\}$. Choose $\eta>0$ so small that
\begin{equation}\label{eq:eta-choice}
s\ \ge\ \frac{s_1}{5}=\frac{1}{10}+\frac{\eta}{5}
\qquad\text{and}\qquad a\ <\ 4s-\eta .
\end{equation}
We distinguish two cases.

\smallskip
\noindent\emph{Case 1: $s\ge s_1/4$.} Take $\ell=0$ and $\sigma=s_1/4\ (\le s)$.
Then \eqref{eq:holder-cond} holds, $\sigma\le\min\{s,s_1\}$, and
$\kappa=\frac{1-2a}{6}>0$ since $a<\tfrac12$. (Here $p(0)=8$ and
$p(s_1/4)=\tfrac{32}{3}$: the largest frequency is placed in $L^8_{x,t}$ at no
derivative cost.)

\smallskip
\noindent\emph{Case 2: $s_1/5\le s<s_1/4$.} Take $\sigma=s$ and
$\ell:=s_1-4s$. Then $0<\ell\le s_1/5\le s$ by \eqref{eq:eta-choice}, so
$\ell\le\min\{s,s_1\}$, and \eqref{eq:holder-cond} holds by construction.
Moreover $\kappa=\frac{1-2a-2\ell}{6}=\frac{8s-2a-2\eta}{6}>0$ by
\eqref{eq:eta-choice}.

\smallskip
In both cases \eqref{eq:after-CS}, the bound for $K(\tau)$ and \eqref{eq:holder-Gk} give
\[
\int_{|\tau|\ge\Lambda}\Lambda_N(\tau)h(\tau)\,d\tau\lesssim\Lambda^{-\kappa}\|h\|_{L^2}\prod_{j=1}^5\|u_j\|_{X^{s,b}},
\]
and taking the supremum over $h$ proves \eqref{eq:correction-quintic}. The
constant depends on $s,a,b$ (through $\eta$), but not on the $u_j$ nor on
$\Lambda$. Finally, decreasing $a$ or increasing $s$ (within the admissible
region) only increases the value of $\kappa$ obtained above, which gives the
last assertion.
\end{proof}

\begin{remark}[On the hypotheses]\label{rem:correction-hyp}
The restriction $s<\tfrac32$ is only used to compute the $\xi$-integral in the bound for $K(\tau)$;
for $s\ge\tfrac32$ the same argument gives the condition $s+a\le2$ instead of
$a\le\tfrac12$ (cf.\ \cite[Proposition~3.10]{Compaan2020}). The restriction
$s>\tfrac1{10}$ comes from H\"older's inequality \eqref{eq:holder-Gk}--\eqref{eq:holder-cond}: for $s\le\tfrac1{10}$
the five factors cannot all be placed in $L^{p}_{x,t}$ with $\sum 1/p_j=\tfrac12$
using only the derivative budget $s$ per factor. This is harmless for our
purposes: the correction term is needed only when $s+\alpha>\tfrac12$, and since
$\alpha<4s$ this forces $s>\tfrac1{10}$. The bound $a<\tfrac12$ is the exact
analogue of the quartic case and is not affected by the order of the
nonlinearity; the order only enters through the value $\tfrac1{10}$.
\end{remark}
\section{Proof of Theorem \ref{teo:boa-colocacao}}\label{sec:proof}

\subsection{Notation, parameters and the boundary operator}\label{subsec:parameters}

In this section $\psi$ denotes the cutoff of Section~\ref{notations},
$\psi\equiv1$ on $[-1,1]$, $\operatorname{supp}\psi\subset[-2,2]$, and
$\psi_T(t)=\psi(t/T)$. We take $0<T\le\tfrac14$, such that
\begin{equation}\label{eq:cutoff-facts}
\psi_T\,\psi=\psi_T,\qquad \psi_{2T}\,\psi_T=\psi_T,\qquad \operatorname{supp}\psi_{2T}\subset[-\tfrac12,\tfrac12].
\end{equation}
We write
\[
M:=\|u_0\|_{H^s(\R^+)}+\|g\|_{H^{\frac{s+1}{3}}(\R^+)} .
\]

First, fix $s$ and $\alpha$ as in Theorem~\ref{teo:boa-colocacao}, so that
$\alpha<4s$, $\alpha<\tfrac12$ and $s+\alpha<\tfrac32$.
\begin{enumerate}
\item[(P1)] Choose $\varepsilon_0>0$ so small that
\begin{equation}\label{eq:eps0}
s-3\varepsilon_0>0,\qquad s+\alpha+3\varepsilon_0<\tfrac32,\qquad
\alpha+6\varepsilon_0<\alpha_X(s-3\varepsilon_0)=\min\{4(s-3\varepsilon_0),1\},
\end{equation}
and, in addition, when $s+\alpha>\tfrac12$,
\begin{equation}\label{eq:eps0-bis}
s-3\varepsilon_0>\tfrac1{10},\qquad \alpha+6\varepsilon_0<\min\{4(s-3\varepsilon_0),\tfrac12\}.
\end{equation}
(This is possible: $\alpha<\min\{4s,\tfrac12\}$ strictly, and if $s+\alpha>\tfrac12$
then $5s>s+\alpha>\tfrac12$.) Set
\[
\tilde s_0:=s-3\varepsilon_0,\qquad \tilde\alpha_0:=\alpha+6\varepsilon_0,\qquad
\sigma_0:=\tilde s_0+\tilde\alpha_0=s+\alpha+3\varepsilon_0\in(0,\tfrac32).
\]
Let $\delta_0=\delta_0(\tilde s_0,\tilde\alpha_0)>0$ be given by
Proposition~\ref{teo:smoothing-x}, and, when $s+\alpha>\tfrac12$, let
$\kappa_0=\kappa(\tilde s_0,\tilde\alpha_0)>0$ be given by
Proposition~\ref{prop:correction-quintic}.
\item[(P2)] Set $\delta:=\min\{\delta_0,\tfrac14\}$ and $\gamma:=\tfrac{3\delta}{8}$,
so that $\tfrac23\gamma=\tfrac\delta4$.
\item[(P3)] Choose $\varepsilon\in(0,\varepsilon_0]$ with
\begin{equation}\label{eq:eps}
\varepsilon\le\delta_0,\qquad 5\varepsilon<\tfrac{\delta}{2},\qquad\text{and}\qquad
5\varepsilon<\gamma\kappa_0\ \text{ when } s+\alpha>\tfrac12 ,
\end{equation}
and set
\[
b:=\tfrac12+\varepsilon,\qquad b':=b-1=-\tfrac12+\varepsilon,\qquad b'':=b'+\delta ,
\]
so that $-\tfrac12<b'<b''\le-\tfrac14+\varepsilon<0$ and $b''>b-1$. Finally let
\begin{equation}\label{eq:mu}
\mu:=\tfrac{\delta}{2}-5\varepsilon\quad\text{if } s+\alpha\le\tfrac12,\qquad
\mu:=\min\Big\{\tfrac{\delta}{2}-5\varepsilon,\ \gamma\kappa_0-5\varepsilon\Big\}\quad\text{if } s+\alpha>\tfrac12 ;
\end{equation}
in both cases $\mu>0$ by \eqref{eq:eps}.
\item[(P4)] Set
\begin{equation}\label{eq:lambda}
\lambda:=\frac{\sigma_0}{2}-\frac14\in\big(-\tfrac14,\tfrac12\big).
\end{equation}
Since $\sigma_0<\tfrac32$ we have $\sigma_0-1<\lambda<\tfrac12$. Consequently
$\lambda$ satisfies the hypothesis \eqref{eq:cond-epsilon-lambda} of
Lemma~\ref{lem:boundary-bourgain-b12} at both regularities used below,
$\sigma=s-3\varepsilon$ and $\sigma=s+\alpha$: indeed
$\sigma-1+3\varepsilon\le\sigma_0-1<\lambda<\tfrac12\le\sigma+\tfrac12$. It also
lies in the ranges $(-2,1)$ and $(\sigma-\tfrac52,\sigma+\tfrac12)$ of
Lemma~\ref{lem:holmer-5.8}(a),(b).
\end{enumerate}

Now, we use the operator
\begin{equation}\label{eq:Ltilde}
\widetilde{\mathcal L}^{\lambda}h:=e^{-i\pi\lambda}\,\mathcal L^{\lambda}_{+}h
=\Big[\frac{(-x)_+^{\lambda-1}}{\Gamma(\lambda)}*\mathcal L\big(\mathcal I_{-\frac\lambda3}h\big)(\cdot,t)\Big](x),
\end{equation}
which has the following properties, all immediate from Section~\ref{boundary}:
$\widetilde{\mathcal L}^{\lambda}h$ is real-valued for real $h$; by Lemma~\ref{holmer2},
\begin{equation}\label{eq:Ltilde-boundary}
\widetilde{\mathcal L}^{\lambda}h(0,t)=h(t);
\end{equation}
by \eqref{forcingk-lambda},
\begin{equation}\label{eq:Ltilde-eq}
(\partial_t+\partial_x^3)\,\widetilde{\mathcal L}^{\lambda}h=3\,\frac{(-x)_+^{\lambda-1}}{\Gamma(\lambda)}\,\mathcal I_{-\frac23-\frac\lambda3}h(t),
\qquad \widetilde{\mathcal L}^{\lambda}h(x,0)=0,
\end{equation}
in the sense of distributions, and the right-hand side is supported in
$\{x\le0\}$; and all the estimates of Lemmas~\ref{lem:holmer-5.8} and
\ref{lem:boundary-bourgain-b12} hold for $\widetilde{\mathcal L}^{\lambda}$, since
$|e^{-i\pi\lambda}|=1$. In particular, by \eqref{eq:cond-epsilon-lambda} at
regularity $\sigma\in\{s-3\varepsilon,\,s+\alpha\}$,
\begin{equation}\label{eq:Ltilde-X}
\|\psi\,\widetilde{\mathcal L}^{\lambda}h\|_{X^{\sigma,b}}\lesssim\|h\|_{H_0^{\frac{\sigma+1}{3}+\varepsilon}(\R^+)} .
\end{equation}

\subsection{The key nonlinear estimates}\label{subsec:key}

The following lemma collects the estimates we need for the quintic nonlinearity. Note that the inputs are multiplied by the cutoff $\psi_T$, ensuring the compact support in time required by Propositions~\ref{teo:smoothing-x} and~\ref{prop:correction-quintic}. Moreover, the factor $T^{-5\varepsilon}$ from Lemma~\ref{lem:time-loc} is absorbed by the $T^\delta$ gain in Lemma~\ref{gvt2}(ii), thanks to \eqref{eq:eps}.

\begin{lemma}\label{lem:key-nonlinear}
Let $f_1,\dots,f_5\in X^{s-3\varepsilon,b}$, $u_j:=\psi_Tf_j$ and
$N:=\partial_x(u_1u_2u_3u_4u_5)$. Then
\begin{equation}\label{eq:key-X}
\|N\|_{X^{\sigma_0,\,b'}}\lesssim T^{\delta-5\varepsilon}\prod_{j=1}^5\|f_j\|_{X^{s-3\varepsilon,b}},
\end{equation}
and, when $s+\alpha>\tfrac12$,
\begin{equation}\label{eq:key-C}
\mathcal C_{\sigma_0}(N)\lesssim T^{\mu}\prod_{j=1}^5\|f_j\|_{X^{s-3\varepsilon,b}} .
\end{equation}
Since $\sigma_0\ge s+\alpha+3\varepsilon\ge s+\alpha$, the same bounds hold for
$\|N\|_{X^{s+\alpha+3\varepsilon,b'}}$, $\|N\|_{X^{s+\alpha,b'}}$ and
$\mathcal C_{s+\alpha+3\varepsilon}(N)$.
\end{lemma}

\begin{proof}
By Lemma~\ref{lem:time-loc}, $\|u_j\|_{X^{\tilde s_0,b}}\le\|u_j\|_{X^{s-3\varepsilon,b}}\lesssim T^{-\varepsilon}\|f_j\|_{X^{s-3\varepsilon,b}}$.
Since $u_1\cdots u_5$ is supported in $|t|\le2T$, we have $N=\psi_{2T}N$ by
\eqref{eq:cutoff-facts}. Hence, by Lemma~\ref{gvt2}(ii) (with $-\tfrac12<b'<b''\le0$)
and Proposition~\ref{teo:smoothing-x} applied with $(\tilde s_0,\tilde\alpha_0)$
(recall $\varepsilon,\delta\le\delta_0$ and that the $u_j$ have compact support in time),
\[
\|N\|_{X^{\sigma_0,b'}}=\|\psi_{2T}N\|_{X^{\sigma_0,b'}}\lesssim T^{\delta}\|N\|_{X^{\sigma_0,b''}}
\lesssim T^{\delta}\prod_{j=1}^5\|u_j\|_{X^{\tilde s_0,b}}\lesssim T^{\delta-5\varepsilon}\prod_{j=1}^5\|f_j\|_{X^{s-3\varepsilon,b}},
\]
which is \eqref{eq:key-X}. For \eqref{eq:key-C} let $\Lambda:=T^{-\gamma}\ge1$ and
split the $L^2_\tau$ norm defining $\mathcal C_{\sigma_0}(N)$ into $|\tau|\le\Lambda$
and $|\tau|\ge\Lambda$. For the first part, Lemma~\ref{lem:low-freq} (with
$\sigma_0\le2$ and $-b'\le\tfrac12$) and \eqref{eq:key-X} give
\[
\Lambda^{\frac16-b'}\|N\|_{X^{\sigma_0,b'}}\lesssim T^{-\frac23\gamma}\,T^{\delta-5\varepsilon}\prod_j\|f_j\|
= T^{\frac34\delta-5\varepsilon}\prod_j\|f_j\|\le T^{\mu}\prod_j\|f_j\| .
\]
For the second part, Proposition~\ref{prop:correction-quintic} applied with
$(\tilde s_0,\tilde\alpha_0)$ (admissible by \eqref{eq:eps0-bis}) gives
\[
\Lambda^{-\kappa_0}\prod_j\|u_j\|_{X^{\tilde s_0,b}}\lesssim T^{\gamma\kappa_0-5\varepsilon}\prod_j\|f_j\|\le T^{\mu}\prod_j\|f_j\| .
\]
Adding the two parts proves \eqref{eq:key-C}. The last assertion follows from
$X^{\sigma_0,b'}\hookrightarrow X^{\sigma,b'}$ for $\sigma\le\sigma_0$ and from the
monotonicity of the weight $\langle\tau\rangle^{\frac{\sigma-2}{3}}$ in $\sigma$.
\end{proof}

\subsection{The linear component}\label{subsec:linear}

Following \cite{Compaan2020}, we split the solution as $u=v+w$, where $v$
solves the linear problem
\begin{equation}
	\begin{cases}
		v_t + v_{xxx} = 0, & x > 0, \ t > 0, \\
		v(x,0) = u_0(x), & x > 0, \\
		v(0,t) = g(t), & t > 0,
	\end{cases}
	\label{linear_pos_bis}
\end{equation}
and $w$ solves the nonlinear problem \eqref{eq:pvif-positivo-nonlinear} with
zero data.

Let $\widetilde{u_0}\in H^s(\R)$ be an extension of $u_0$ with
$\|\widetilde{u_0}\|_{H^s(\R)}\le 2\|u_0\|_{H^s(\R^+)}$ and set
\begin{equation}\label{eq:h0}
h_0(t):=\psi(t)\Big(g(t)-W_\R(t)\widetilde{u_0}\big|_{x=0}\Big),\qquad t>0 .
\end{equation}
By Lemma~\ref{lem:holmer-5.5}(b),
\[
\big\|\psi(t)W_\R(t)\widetilde{u_0}|_{x=0}\big\|_{H^{\frac{s+1}{3}}(\R_t)}\lesssim\|u_0\|_{H^s(\R^+)},
\qquad\text{hence}\qquad \|h_0\|_{H^{\frac{s+1}{3}}(\R^+)}\lesssim M .
\]
Moreover $h_0\in H_0^{\frac{s+1}{3}}(\R^+)$ with
$\|h_0\|_{H_0^{\frac{s+1}{3}}(\R^+)}\lesssim M$: for $s<\tfrac12$ this follows from
Lemma~\ref{sobolevh0}(i), since $\tfrac{s+1}{3}<\tfrac12$; for $\tfrac12<s<\tfrac32$
one has $\tfrac12<\tfrac{s+1}{3}<\tfrac56$, and the extension by zero of $h_0$
belongs to $H^{\frac{s+1}{3}}(\R)$ because $h_0(0)=g(0)-u_0(0)=0$ by the
compatibility condition assumed in Theorem~\ref{teo:boa-colocacao}
(see \cite[Proposition~2.4]{CK}, \cite[Lemma~4.3]{Holmerkdv}, \cite[Lemma~3.1]{Compaan2020}).
This is where the restriction $s\neq\tfrac12$ enters. Note that
$\operatorname{supp}h_0\subset[0,2]$.

By \eqref{eq:Ltilde-boundary}--\eqref{eq:Ltilde-eq}, the function
\begin{equation}\label{eq:v-formula}
v(x,t):=W_\R(t)\widetilde{u_0}(x)+\widetilde{\mathcal L}^{\lambda}h_0(x,t)
\end{equation}
solves, in the sense of distributions on $\R\times\R$,
\begin{equation}\label{forcingk_bis}
	\begin{cases}
		(\partial_t+\partial_x^3)v=3\,\dfrac{(-x)_+^{\lambda-1}}{\Gamma(\lambda)}\,\mathcal{I}_{-\frac{2}{3}-\frac\lambda3}h_0(t),& (x,t)\in \R\times\R,\\[6pt]
		v(x,0)=\widetilde{u_0}(x),& x\in\R,
	\end{cases}
\end{equation}
whose right-hand side vanishes for $x>0$, and $v(0,t)=W_\R(t)\widetilde{u_0}|_{x=0}+h_0(t)=g(t)$
for $0<t\le 1$. Hence the restriction of $v$ to $\R^+\times(0,1)$ solves
\eqref{linear_pos_bis}.

\smallskip
\noindent\emph{Regularity of $v$.} By Lemma~\ref{lem:holmer-5.5}(a),(b) for the
group and Lemma~\ref{lem:holmer-5.8}(a),(b) for $\widetilde{\mathcal L}^{\lambda}$
(the hypotheses on $\lambda$ hold by (P4), and $h_0$ has compact support in $[0,\infty)$),
\begin{equation}\label{eq:v-traces}
\psi v\in C(\R_t;H^s(\R_x))\cap C(\R_x;H^{\frac{s+1}{3}}(\R^+_t)),\qquad
\|\psi v\|_{C(\R_t;H^s_x)}+\|\psi v\|_{C(\R_x;H^{\frac{s+1}{3}}_t)}\lesssim M .
\end{equation}
In Bourgain spaces we only have $\psi v\in X^{s-3\varepsilon,b}$: by
Lemma~\ref{lem:holmer-5.5}(d) and by \eqref{eq:Ltilde-X} at regularity
$\sigma=s-3\varepsilon$ (recall that $\tfrac{\sigma+1}{3}+\varepsilon=\tfrac{s+1}{3}$,
so the $\varepsilon$-loss of Lemma~\ref{lem:boundary-bourgain-b12} is exactly
compensated by the $3\varepsilon$ decrease of spatial regularity),
\begin{equation}\label{eq:v-bourgain}
\|\psi v\|_{X^{s-3\varepsilon,b}}
\le \|\psi W_\R(t)\widetilde{u_0}\|_{X^{s-3\varepsilon,b}}
   +\|\psi\widetilde{\mathcal L}^{\lambda}h_0\|_{X^{s-3\varepsilon,b}}
\lesssim \|u_0\|_{H^{s}(\R^+)}+\|h_0\|_{H_0^{\frac{s+1}{3}}(\R^+)}
\lesssim M .
\end{equation}
This is the only place where regularity is lost, and it is compensated below by
the nonlinear smoothing effect.

\subsection{The nonlinear component: the integral equation}\label{subsec:nonlinear-eq}

We look for $w$ as a solution on $\R\times(0,T)$ of the extended forced problem
\begin{equation}
 	\begin{cases}
		w_t + w_{xxx} + \partial_x\big((v+w)^{5}\big) = -\,3\,\dfrac{(-x)_+^{\lambda-1}}{\Gamma(\lambda)}\,\mathcal{I}_{-\frac{2}{3}-\frac\lambda3}h(t), & x \in \R, \ t \in(0,T), \\[6pt]
		w(x,0) = 0, & x \in \R,
	\end{cases}
	\label{eq:pvif-positivo-nonlinear-bis-exetending}
\end{equation}
where $v$ is the function \eqref{eq:v-formula} defined on all of $\R\times\R$ and
$h$ is a boundary forcing, to be chosen so that $w(0,t)=0$; restricted to $x>0$
the right-hand side vanishes and \eqref{eq:pvif-positivo-nonlinear-bis-exetending}
reduces to \eqref{eq:pvif-positivo-nonlinear}.

By the Duhamel formula and \eqref{eq:Ltilde-eq}, we are led to the fixed point
problem $w=\Phi(w)$, where
\begin{equation}
	\Phi(w) := -\,\psi(t)\,\mathcal{D}\,\partial_x\big(\psi_T(v+w)\big)^5
	           -\psi(t)\,\widetilde{\mathcal{L}}^{\lambda} h ,
	\label{eq:operador-ponto-fixo}
\end{equation}
\begin{equation}
	h(t) := -\Big[\psi(t)\,\mathcal{D}\,\partial_x\big(\psi_T(v+w)\big)^5(x,t)\Big]\Big|_{x=0},
	\qquad t>0 .
	\label{eq:h-def}
\end{equation}
Three comments are in order. First, for $0\le t\le T$ we have $\psi=\psi_T=1$, and $\mathcal DF(t)$
only depends on $F|_{[0,t]}$, so on $[0,T]$ the right-hand side of
\eqref{eq:operador-ponto-fixo} is $-\mathcal D\,\partial_x(v+w)^5-\widetilde{\mathcal L}^{\lambda}h$;
thus a fixed point solves \eqref{eq:pvif-positivo-nonlinear-bis-exetending} on
$\R\times(0,T)$, both $\mathcal D F$ and $\widetilde{\mathcal L}^{\lambda}h$ vanishing at $t=0$.
Second, the cutoff $\psi_T$ inside the nonlinearity provides the compact support
in time required by the multilinear estimates and, through
Lemma~\ref{lem:key-nonlinear}, the smallness in $T$. Third, by
\eqref{eq:Ltilde-boundary}, for a fixed point $w$ and $0<t\le 1$,
\begin{equation}\label{eq:w-boundary}
w(0,t)=-\Big[\mathcal D\,\partial_x\big(\psi_T(v+w)\big)^5\Big]_{x=0}-h(t)=h(t)-h(t)=0,
\end{equation}
which is the boundary condition in \eqref{eq:pvif-positivo-nonlinear}.

In \eqref{eq:h-def}, $h$ is the restriction to $t>0$ of a function of $t\in\R$;
we regard it as an element of $H_0^{\frac{s+\alpha+1}{3}+\varepsilon}(\R^+)$ through the
$H_0(\R^+_t)$ version of Lemma~\ref{lem:duhamel-holmer}(b) (which requires
$s+\alpha+3\varepsilon<\tfrac72$, clearly satisfied); $h$ is supported in $[0,2]$,
and $\widetilde{\mathcal L}^{\lambda}h$ is defined by density.

We will find the fixed point in the closed ball
\[
B_R:=\big\{w\in X^{s+\alpha,b}:\ \|w\|_{X^{s+\alpha,b}}\le R\big\},\qquad R:=1,
\]
for $T=T(M)\in(0,\tfrac14]$ small enough. Recall that
$X^{s+\alpha,b}\hookrightarrow C(\R_t;H^{s+\alpha}(\R_x))$ since $b>\tfrac12$, and
that $\|w\|_{X^{s-3\varepsilon,b}}\le\|w\|_{X^{s+\alpha,b}}$.

\subsection{Estimate of the boundary forcing $h$}\label{subsec:h}

Let $w\in B_R$ and set $u:=\psi_T(v+w)=\psi_T(\psi v)+\psi_T w$ (by
\eqref{eq:cutoff-facts}) and $N:=\partial_x(u^5)$. Define
\begin{equation}\label{eq:beta}
\beta(s,\alpha)=\begin{cases}
0,& s+\alpha\le\tfrac12,\\
1,& s+\alpha>\tfrac12 .
\end{cases}
\end{equation}
We apply Lemma~\ref{lem:duhamel-holmer}(b) at spatial regularity $s+\alpha+3\varepsilon$
(so that the time regularity is $\tfrac{s+\alpha+3\varepsilon+1}{3}=\tfrac{s+\alpha+1}{3}+\varepsilon$).
Since $2+3b'=\tfrac12+3\varepsilon$, the first bound of Lemma~\ref{lem:duhamel-holmer}(b)
applies exactly when $s+\alpha\le\tfrac12$, i.e.\ when $\beta(s,\alpha)=0$. Then,
by Lemma~\ref{lem:key-nonlinear} with $f_j\in\{\psi v,w\}$ and \eqref{eq:v-bourgain},
\begin{equation}\label{less_reg}
\begin{split}
\| h\|_{H_0^{\frac{s+\alpha+1}{3}+\varepsilon}(\R^+)}
&\lesssim \|N\|_{X^{s+\alpha+3\varepsilon,\,b'}}+\beta(s,\alpha)\,\mathcal C_{s+\alpha+3\varepsilon}(N)\\
&\lesssim T^{\mu}\big(\|\psi v\|_{X^{s-3\varepsilon,b}}+\|w\|_{X^{s-3\varepsilon,b}}\big)^5
\lesssim T^{\mu}\big(M+R\big)^5 ,
\end{split}
\end{equation}
where we used $\delta-5\varepsilon\ge\mu$.

\subsection{$\Phi$ maps $B_R$ into itself}\label{subsec:selfmap}

Let $w\in B_R$ and $N$ be as above. By Lemma~\ref{gvt2}(i),
Lemma~\ref{lem:duhamel-holmer}(d) (with $b-1=b'$), \eqref{eq:Ltilde-X} at
regularity $s+\alpha$, Lemma~\ref{lem:key-nonlinear} and \eqref{less_reg},
\begin{equation}\label{eq:selfmap}
\begin{split}
\|\Phi(w)\|_{X^{s+\alpha,b}}
&\le \|\psi\,\mathcal D N\|_{X^{s+\alpha,b}}+\|\psi\,\widetilde{\mathcal L}^{\lambda}h\|_{X^{s+\alpha,b}}\\
&\lesssim \|N\|_{X^{s+\alpha,\,b'}}+\|h\|_{H_0^{\frac{s+\alpha+1}{3}+\varepsilon}(\R^+)}
\lesssim T^{\mu}\big(M+R\big)^5 .
\end{split}
\end{equation}
Hence there is $C_1=C_1(s,\alpha,\varepsilon,\delta)$ with
$\|\Phi(w)\|_{X^{s+\alpha,b}}\le C_1T^{\mu}(M+1)^5$, and $\Phi(B_R)\subset B_R$
as soon as
\begin{equation}\label{eq:T1}
C_1T^{\mu}(M+1)^5\le 1 .
\end{equation}

\subsection{$\Phi$ is a contraction}\label{subsec:contraction}

Let $w_1,w_2\in B_R$, $u_i:=\psi_T(v+w_i)$, $N_i:=\partial_x(u_i^5)$ and let $h_i$
be the corresponding forcings \eqref{eq:h-def}. Then
\begin{equation}\label{eq:phi-difference}
\Phi(w_1)-\Phi(w_2)
=-\psi(t)\,\mathcal D\,[N_1-N_2]-\psi(t)\,\widetilde{\mathcal L}^{\lambda}(h_1-h_2),
\qquad
h_1-h_2=-\big[\psi\,\mathcal D[N_1-N_2]\big]_{x=0}.
\end{equation}
We have that,
\begin{equation}\label{eq:h-difference}
N_1-N_2=\partial_x\Big[\psi_T(w_1-w_2)\,\mathcal P\big(u_1,u_2\big)\Big],
\qquad
\mathcal P(u_1,u_2):=\sum_{j=0}^{4}u_1^{4-j}u_2^{j}.
\end{equation}
 Exactly as in
\eqref{less_reg}--\eqref{eq:selfmap}, Lemma~\ref{lem:key-nonlinear} gives
\begin{equation}\label{eq:contraction-estimate}
\begin{split}
\|\Phi(w_1)-\Phi(w_2)\|_{X^{s+\alpha,b}}
&\lesssim \|N_1-N_2\|_{X^{s+\alpha,b'}}+\|h_1-h_2\|_{H_0^{\frac{s+\alpha+1}{3}+\varepsilon}(\R^+)}\\
&\lesssim T^{\mu}\big(\|\psi v\|_{X^{s-3\varepsilon,b}}+\|w_1\|_{X^{s-3\varepsilon,b}}+\|w_2\|_{X^{s-3\varepsilon,b}}\big)^4
      \|w_1-w_2\|_{X^{s-3\varepsilon,b}}\\
&\le C_2\,T^{\mu}(M+1)^4\,\|w_1-w_2\|_{X^{s+\alpha,b}} .
\end{split}
\end{equation}
Choosing $T=T(M)\in(0,\tfrac14]$ so small that, besides \eqref{eq:T1},
\begin{equation}\label{eq:T2}
C_2T^{\mu}(M+1)^4\le\tfrac12 ,
\end{equation}
$\Phi$ is a contraction on $B_R$, and it has a unique fixed point $w\in B_R$.
Note that $T$ depends only on $M$ (and on $s,\alpha$), i.e.\ on the norms of the
data, as claimed.

\subsection{Conclusion}\label{subsec:conclusion}

Let $w\in B_R$ be the fixed point and $u:=v+w$ restricted to $\R^+\times[0,T]$.

\smallskip\noindent\emph{$w$ solves \eqref{eq:pvif-positivo-nonlinear}.}
On $[0,T]$ we have $w=-\mathcal D\,\partial_x(v+w)^5-\widetilde{\mathcal L}^{\lambda}h$, so by the
Duhamel formula and \eqref{eq:Ltilde-eq} $w$ solves
\eqref{eq:pvif-positivo-nonlinear-bis-exetending} in the sense of distributions on
$\R\times(0,T)$; its restriction to $x>0$ solves the first equation in
\eqref{eq:pvif-positivo-nonlinear}. Moreover $w(x,0)=0$ because both terms
vanish at $t=0$, and $w(0,t)=0$ for $0<t\le T$ by \eqref{eq:w-boundary}.
Consequently $u=v+w$ solves \eqref{eq:pvif-positivo} on $\R^+\times(0,T)$, with
$u(x,0)=u_0(x)$ and $u(0,t)=g(t)$. Since $v$, $\widetilde{\mathcal L}^{\lambda}$ and
the nonlinearity are real, $w$ and $u$ are real-valued.

\smallskip\noindent\emph{Spatial regularity.} Since $w\in X^{s+\alpha,b}$ with
$b>\tfrac12$, $w\in C(\R_t;H^{s+\alpha}(\R_x))$, hence
$w\in C([0,T];H^{s+\alpha}(\R^+))$. Together with \eqref{eq:v-traces} this gives
$v\in C([0,T];H^{s}(\R^+))$ and $u\in C([0,T];H^{s}(\R^+))$.

\smallskip\noindent\emph{Time traces.} For the Duhamel term,
Lemma~\ref{lem:duhamel-holmer}(b) at regularity $s+\alpha$ (hence with time
regularity $\tfrac{s+\alpha+1}{3}$) and Lemma~\ref{lem:key-nonlinear} give
$\psi\,\mathcal D N\in C(\R_x;H^{\frac{s+\alpha+1}{3}}(\R^+_t))$. For the boundary
term, since $h\in H_0^{\frac{s+\alpha+1}{3}+\varepsilon}(\R^+)\subset H_0^{\frac{s+\alpha+1}{3}}(\R^+)$,
Lemma~\ref{lem:holmer-5.8}(b) with $\lambda\in(-2,1)$ gives
$\psi\,\widetilde{\mathcal L}^{\lambda}h\in C(\R_x;H_0^{\frac{s+\alpha+1}{3}}(\R^+_t))$. Therefore
$w\in C(\R^+_x;H^{\frac{s+1+\alpha}{3}}(0,T))$, which is the last assertion of
Theorem~\ref{teo:boa-colocacao}. \hfill$\square$

\begin{remark}[Origin of $\alpha_{\max}$]\label{rem:alphamax}
The proof makes transparent where the three constraints in \eqref{ganho} come
from. The constraint $\alpha<4s=\alpha_X(s)$ (for $s<\tfrac14$) is the range of
the nonlinear smoothing estimate in $X^{s,b}$, Proposition~\ref{teo:smoothing-x},
used in \eqref{eq:key-X}. The constraint $\alpha<\tfrac12$ is the range of the
correction estimate, Proposition~\ref{prop:correction-quintic}, used in
\eqref{eq:key-C}; it is only needed when $s+\alpha>\tfrac12$, since otherwise
the time trace of the Duhamel term is controlled by the $X^{s+\alpha+3\varepsilon,b'}$
norm alone (Lemma~\ref{lem:duhamel-holmer}(b)). The constraint $s+\alpha<\tfrac32$
is the condition under which a parameter $\lambda$ satisfying
\eqref{eq:cond-epsilon-lambda} at regularity $s+\alpha$ exists, see (P4). Any
improvement of Proposition~\ref{prop:correction-quintic} beyond $a<\tfrac12$, or
of Lemma~\ref{lem:boundary-bourgain-b12}, would enlarge the admissible range
accordingly; the restriction $\alpha<4s$ for small $s$ is inherent to the
critical problem on the line.
\end{remark}
\section{Proof of Theorem \ref{teo:boa-colocacao-left}}\label{sec:proof-left}

The proof follows the ideas of Section~\ref{sec:proof}, with two
differences. First, on the negative half-line two boundary conditions
are imposed at $x=0$, so two forcing operators, with different
parameters $\lambda_1\neq\lambda_2$, are needed. Second, the forcing
terms must now be supported in the set $\{x\ge0\}$, so that they vanish on the
half-line $x<0$ where the equation is posed. For this reason we use the
operators $\mathcal L^{\lambda}_{-}$ instead of $\mathcal L^{\lambda}_{+}$.

In this section $s$ and $\alpha$ are as in the hypotheses of
Theorem~\ref{teo:boa-colocacao-left}, the parameters $\varepsilon_0$, $\sigma_0$,
$\delta$, $\gamma$, $\varepsilon$, $b$, $b'$, $b''$ and $\mu$ are chosen exactly as
in (P1)--(P3) of Section~\ref{subsec:parameters}, $0<T\le\tfrac14$, and
\[
M:=\|u_0\|_{H^s(\R^-)}+\|g_1\|_{H^{\frac{s+1}{3}}(\R^+)}+\|g_2\|_{H^{\frac s3}(\R^+)} .
\]

\subsection{The forcing operators and the choice of $\lambda_1,\lambda_2$}\label{subsec:left-operators}

We use the operators $\mathcal L^{\lambda}_{-}$ of Section~\ref{boundary}. For
real $\lambda$ and real $g$ the function $\mathcal L^{\lambda}_{-}g$ is real-valued,
and
\begin{equation}\label{eq:left-forcing-eq}
(\partial_t+\partial_x^3)\,\mathcal L^{\lambda}_{-}g=3\,\frac{x_+^{\lambda-1}}{\Gamma(\lambda)}\,\mathcal I_{-\frac23-\frac\lambda3}g(t),
\qquad \mathcal L^{\lambda}_{-}g(x,0)=0,
\end{equation}
in the sense of distributions, where the right-hand side is supported in
$\{x\ge0\}$. By Lemma~\ref{holmer1},
$\partial_x\mathcal L^{\lambda}_{-}g=\mathcal L^{\lambda-1}_{-}\mathcal I_{-\frac13}g$,
which is continuous in $x$ when $\lambda>-1$. Hence, by Lemma~\ref{holmer2}, for
$\lambda>-1$,
\begin{equation}\label{eq:left-values}
\mathcal L^{\lambda}_{-}g(0,t)=2\sin\Big(\frac{\pi}{3}\lambda+\frac{\pi}{6}\Big)g(t),
\qquad
\partial_x\mathcal L^{\lambda}_{-}g(0,t)
=2\sin\Big(\frac{\pi}{3}\lambda-\frac{\pi}{6}\Big)\mathcal I_{-\frac13}g(t).
\end{equation}

\smallskip\noindent\emph{Choice of the parameters.} We set
\begin{equation}\label{eq:left-lambdas}
\lambda_1:=\frac{\sigma_0}{2}-\frac14,\qquad \lambda_2:=\frac{\lambda_1}{2}+\frac14 .
\end{equation}
Since $0<\sigma_0<\tfrac32$, we have
\[
\max\{\sigma_0-1,\,-\tfrac14\}<\lambda_1<\lambda_2<\tfrac12,\qquad 0<\lambda_2-\lambda_1<\tfrac38 .
\]
Consequently, exactly as in (P4), both $\lambda_1$ and $\lambda_2$ satisfy the
hypothesis \eqref{eq:cond-epsilon-lambda} of Lemma~\ref{lem:boundary-bourgain-b12}
at the two regularities $\sigma=s-3\varepsilon$ and $\sigma=s+\alpha$, and they lie
in the ranges $(\sigma-\tfrac52,\sigma+\tfrac12)\cap(-\infty,\tfrac12)$, $(-2,1)$ and $(-1,2)$ of
Lemma~\ref{lem:holmer-5.8}(a),(b),(c) for $\sigma\in\{s,\,s+\alpha\}$. Moreover
$\sin\big[\tfrac\pi3(\lambda_2-\lambda_1)\big]\neq0$.

Now, let
\begin{equation}\label{eq:left-A}
A := \frac{1}{\sqrt{3}\, \sin\big[\frac{\pi}{3}(\lambda_2 - \lambda_1)\big]}
\begin{bmatrix}
\sin \left( \frac{\pi}{3} \lambda_2 - \frac{\pi}{6} \right) & -\sin \left( \frac{\pi}{3} \lambda_2 + \frac{\pi}{6} \right) \\[6pt]
-\sin \left( \frac{\pi}{3} \lambda_1 - \frac{\pi}{6} \right) & \sin \left( \frac{\pi}{3} \lambda_1 + \frac{\pi}{6} \right)
\end{bmatrix}.
\end{equation}
A direct computation gives
\[
\sin\Big(\frac{\pi}{3}\lambda_1+\frac{\pi}{6}\Big)\sin\Big(\frac{\pi}{3}\lambda_2-\frac{\pi}{6}\Big)
-\sin\Big(\frac{\pi}{3}\lambda_2+\frac{\pi}{6}\Big)\sin\Big(\frac{\pi}{3}\lambda_1-\frac{\pi}{6}\Big)
=\frac{\sqrt3}{2}\,\sin\Big[\frac{\pi}{3}(\lambda_2-\lambda_1)\Big],
\]
so that $A$ is the inverse of the matrix of boundary values in
\eqref{eq:left-values}:
\begin{equation}\label{eq:left-inverse}
2\begin{bmatrix}
\sin \left( \frac{\pi}{3} \lambda_1 + \frac{\pi}{6} \right) & \sin \left( \frac{\pi}{3} \lambda_2 + \frac{\pi}{6} \right) \\[6pt]
\sin \left( \frac{\pi}{3} \lambda_1 - \frac{\pi}{6} \right) & \sin \left( \frac{\pi}{3} \lambda_2 - \frac{\pi}{6} \right)
\end{bmatrix}A=\begin{bmatrix}1&0\\0&1\end{bmatrix}.
\end{equation}

\begin{lemma}\label{lem:left-boundary}
Let $r\in\R$, and let $\gamma_1\in H_0^{r}(\R^+)$ and $\gamma_2\in H_0^{r-\frac13}(\R^+)$
be real-valued and supported in $[0,2]$. Define
\begin{equation}\label{eq:left-h12}
\begin{bmatrix}
h_1 \\
h_2
\end{bmatrix}
:= A
\begin{bmatrix}
\gamma_1 \\
\psi\,\mathcal{I}_{\frac13}\gamma_2
\end{bmatrix},
\qquad
V:=\mathcal L^{\lambda_1}_-h_1+\mathcal L^{\lambda_2}_-h_2 .
\end{equation}
Then $h_1,h_2$ are real-valued, supported in $[0,2]$, and
\begin{equation}\label{eq:left-h-bound}
\|h_1\|_{H_0^{r}(\R^+)}+\|h_2\|_{H_0^{r}(\R^+)}
\lesssim\|\gamma_1\|_{H_0^{r}(\R^+)}+\|\gamma_2\|_{H_0^{r-\frac13}(\R^+)} .
\end{equation}
Moreover
\begin{equation}\label{eq:left-V-boundary}
V(0,t)=\gamma_1(t)\quad\text{and}\quad \partial_xV(0,t)=\gamma_2(t)\qquad\text{for } 0<t<1 .
\end{equation}
\end{lemma}

\begin{proof}
The matrix $A$ is real and $\mathcal I_{\frac13}\gamma_2$ is supported in
$[0,\infty)$, which gives the first assertions. The bound
\eqref{eq:left-h-bound} follows from Lemma~\ref{estiR-L}(iii) (with
$\alpha=\tfrac13$ and $\mu=\psi$) and a density argument. By
\eqref{eq:left-values} and \eqref{eq:left-inverse}, $V(0,t)=\gamma_1(t)$ and
\[
\partial_xV(0,t)=\mathcal I_{-\frac13}\big(\psi\,\mathcal I_{\frac13}\gamma_2\big)(t).
\]
The operator $\mathcal I_{-\frac13}$ is the convolution with a distribution
supported in $[0,\infty)$, so $\mathcal I_{-\frac13}f$ on $(-\infty,1)$ depends
only on $f$ on $(-\infty,1)$. Since $\psi=1$ on $[-1,1]$, we get, for $t<1$,
$\partial_xV(0,t)=\mathcal I_{-\frac13}\mathcal I_{\frac13}\gamma_2(t)=\gamma_2(t)$.
\end{proof}

\subsection{The linear component}\label{subsec:left-linear}

Let $\widetilde{u_0}\in H^s(\R)$ be an extension of $u_0$ with
$\|\widetilde{u_0}\|_{H^s(\R)}\le2\|u_0\|_{H^s(\R^-)}$, and set, for $t>0$,
\[
\gamma_1^0(t):=\psi(t)\Big(g_1(t)-W_\R(t)\widetilde{u_0}\big|_{x=0}\Big),\qquad
\gamma_2^0(t):=\psi(t)\Big(g_2(t)-\partial_xW_\R(t)\widetilde{u_0}\big|_{x=0}\Big).
\]
Exactly as in Section~\ref{subsec:linear}, using the compatibility condition
$u_0(0)=g_1(0)$ when $s>\tfrac12$, we have $\gamma_1^0\in H_0^{\frac{s+1}{3}}(\R^+)$
with norm $\lesssim M$. By Lemma~\ref{lem:holmer-5.5}(c),
$\psi(t)\partial_xW_\R(t)\widetilde{u_0}|_{x=0}\in H^{\frac s3}(\R_t)$ with norm
$\lesssim\|u_0\|_{H^s(\R^-)}$; since $0<\tfrac s3<\tfrac12$,
Lemma~\ref{sobolevh0}(i) gives $\gamma_2^0\in H_0^{\frac s3}(\R^+)$ with norm
$\lesssim M$, and no compatibility condition is needed for $g_2$. Both functions
are supported in $[0,2]$. Let $(h_1^0,h_2^0)$ be given by \eqref{eq:left-h12}
with $(\gamma_1,\gamma_2)=(\gamma_1^0,\gamma_2^0)$; by \eqref{eq:left-h-bound}
with $r=\tfrac{s+1}{3}$,
\begin{equation}\label{eq:left-h0-bound}
\|h_1^0\|_{H_0^{\frac{s+1}{3}}(\R^+)}+\|h_2^0\|_{H_0^{\frac{s+1}{3}}(\R^+)}\lesssim M .
\end{equation}
We define
\begin{equation}\label{eq:left-v}
v(x,t):=W_\R(t)\widetilde{u_0}(x)+\mathcal L^{\lambda_1}_-h_1^0(x,t)+\mathcal L^{\lambda_2}_-h_2^0(x,t).
\end{equation}
By \eqref{eq:left-forcing-eq}, $v$ solves on $\R\times\R$, in the sense of
distributions,
\[
(\partial_t+\partial_x^3)v=3\sum_{j=1}^2\frac{x_+^{\lambda_j-1}}{\Gamma(\lambda_j)}\,\mathcal I_{-\frac23-\frac{\lambda_j}{3}}h_j^0(t),
\qquad v(x,0)=\widetilde{u_0}(x),
\]
whose right-hand side vanishes for $x<0$, and by \eqref{eq:left-V-boundary}
$v(0,t)=g_1(t)$ and $\partial_xv(0,t)=g_2(t)$ for $0<t<1$. Hence the
restriction of $v$ to $\R^-\times(0,1)$ solves \eqref{linear_neg}; moreover $v$
is real-valued.

By Lemma~\ref{lem:holmer-5.5}(a),(b) and Lemma~\ref{lem:holmer-5.8}(a),(b), together
with \eqref{eq:left-h0-bound},
\begin{equation}\label{eq:left-v-traces}
\|\psi v\|_{C(\R_t;H^s_x)}+\|\psi v\|_{C(\R_x;H^{\frac{s+1}{3}}_t)}\lesssim M ,
\end{equation}
and by Lemma~\ref{lem:holmer-5.5}(d) and Lemma~\ref{lem:boundary-bourgain-b12} at
regularity $\sigma=s-3\varepsilon$ (for which $\tfrac{\sigma+1}{3}+\varepsilon=\tfrac{s+1}{3}$),
\begin{equation}\label{eq:left-v-bourgain}
\|\psi v\|_{X^{s-3\varepsilon,b}}\lesssim\|u_0\|_{H^s(\R^-)}+\|h_1^0\|_{H_0^{\frac{s+1}{3}}(\R^+)}+\|h_2^0\|_{H_0^{\frac{s+1}{3}}(\R^+)}\lesssim M .
\end{equation}

\subsection{The nonlinear component}\label{subsec:left-nonlinear}

We look for $w$ as a solution on $\R\times(0,T)$ of
\begin{equation}\label{eq:left-w-extended}
\begin{cases}
w_t+w_{xxx}+\partial_x\big((v+w)^5\big)=-3\displaystyle\sum_{j=1}^2\frac{x_+^{\lambda_j-1}}{\Gamma(\lambda_j)}\,\mathcal I_{-\frac23-\frac{\lambda_j}{3}}h_j(t),& x\in\R,\ t\in(0,T),\\[8pt]
w(x,0)=0,& x\in\R,
\end{cases}
\end{equation}
where $v$ is the function \eqref{eq:left-v} and $h_1,h_2$ are boundary forcings
to be chosen so that $w(0,t)=w_x(0,t)=0$; restricted to $x<0$ the right-hand
side vanishes and \eqref{eq:left-w-extended} reduces to the equation in
\eqref{eq:pvif-negativo-nonlinear}. For $w\in X^{s+\alpha,b}$ let
\[
N:=\partial_x\big(\psi_T(v+w)\big)^5,\qquad
\gamma_1:=-\big[\psi\,\mathcal D N\big]_{x=0},\qquad
\gamma_2:=-\big[\psi\,\partial_x\mathcal D N\big]_{x=0},\qquad t>0,
\]
let $(h_1,h_2)$ be given by \eqref{eq:left-h12}, and define
\begin{equation}\label{eq:left-Phi}
\Phi(w):=-\psi\,\mathcal D N-\psi\big(\mathcal L^{\lambda_1}_-h_1+\mathcal L^{\lambda_2}_-h_2\big).
\end{equation}
As in Section~\ref{subsec:nonlinear-eq}, on $[0,T]$ we have $\psi=\psi_T=1$, so a
fixed point of $\Phi$ solves \eqref{eq:left-w-extended} on $\R\times(0,T)$ by the
Duhamel formula and \eqref{eq:left-forcing-eq}, and by
\eqref{eq:left-V-boundary}, for $0<t<1$,
\begin{equation}\label{eq:left-w-boundary}
w(0,t)=\gamma_1(t)-\gamma_1(t)=0,\qquad \partial_xw(0,t)=\gamma_2(t)-\gamma_2(t)=0 .
\end{equation}
The functions $\gamma_1,\gamma_2$ are supported in $[0,2]$, and they belong to
the $H_0(\R^+)$ spaces below by the $H_0(\R^+_t)$ versions of
Lemma~\ref{lem:duhamel-holmer}(b),(c).

\smallskip\noindent\emph{Estimate of the boundary forcings.} Let
$w\in B_R=\{w\in X^{s+\alpha,b}:\|w\|_{X^{s+\alpha,b}}\le R\}$, $R:=1$. The
estimate of $\gamma_1$ is identical to \eqref{less_reg}, with
\eqref{eq:left-v-bourgain} in place of \eqref{eq:v-bourgain}:
\[
\|\gamma_1\|_{H_0^{\frac{s+\alpha+1}{3}+\varepsilon}(\R^+)}
\lesssim\|N\|_{X^{s+\alpha+3\varepsilon,b'}}+\beta(s,\alpha)\,\mathcal C_{s+\alpha+3\varepsilon}(N)
\lesssim T^{\mu}(M+R)^5 .
\]
For $\gamma_2$ no correction term is needed: since
$0\le s+\alpha+3\varepsilon\le\sigma_0<\tfrac32$, Lemma~\ref{lem:duhamel-holmer}(c)
at regularity $s+\alpha+3\varepsilon$ and \eqref{eq:key-X} give
\[
\|\gamma_2\|_{H_0^{\frac{s+\alpha}{3}+\varepsilon}(\R^+)}
\lesssim\|N\|_{X^{s+\alpha+3\varepsilon,b'}}\lesssim T^{\delta-5\varepsilon}(M+R)^5\le T^{\mu}(M+R)^5 .
\]
Therefore, by \eqref{eq:left-h-bound} with $r=\tfrac{s+\alpha+1}{3}+\varepsilon$,
\begin{equation}\label{eq:left-h-est}
\|h_1\|_{H_0^{\frac{s+\alpha+1}{3}+\varepsilon}(\R^+)}+\|h_2\|_{H_0^{\frac{s+\alpha+1}{3}+\varepsilon}(\R^+)}
\lesssim T^{\mu}(M+R)^5 .
\end{equation}

\smallskip\noindent\emph{Fixed point.} By Lemma~\ref{gvt2}(i),
Lemma~\ref{lem:duhamel-holmer}(d), Lemma~\ref{lem:boundary-bourgain-b12} at
regularity $s+\alpha$ for $\lambda_1$ and $\lambda_2$,
Lemma~\ref{lem:key-nonlinear} and \eqref{eq:left-h-est},
\[
\|\Phi(w)\|_{X^{s+\alpha,b}}
\lesssim\|N\|_{X^{s+\alpha,b'}}+\sum_{j=1}^2\|h_j\|_{H_0^{\frac{s+\alpha+1}{3}+\varepsilon}(\R^+)}
\lesssim T^{\mu}(M+R)^5 .
\]
The map $w\mapsto(N,\gamma_1,\gamma_2,h_1,h_2)$ has the same multilinear
structure as in Section~\ref{sec:proof}, the passage from $(\gamma_1,\gamma_2)$ to
$(h_1,h_2)$ being linear. Hence, using \eqref{eq:h-difference} exactly as in
Section~\ref{subsec:contraction}, for $w_1,w_2\in B_R$,
\[
\|\Phi(w_1)-\Phi(w_2)\|_{X^{s+\alpha,b}}\lesssim T^{\mu}(M+1)^4\,\|w_1-w_2\|_{X^{s+\alpha,b}} .
\]
Choosing $T=T(M)\in(0,\tfrac14]$ small enough, $\Phi$ is a contraction on $B_R$
and has a unique fixed point $w\in B_R$.

\subsection{Conclusion}\label{subsec:left-conclusion}

Let $w$ be the fixed point and $u:=v+w$ restricted to $\R^-\times[0,T]$. By
\eqref{eq:left-w-extended} and \eqref{eq:left-w-boundary}, $w$ solves
\eqref{eq:pvif-negativo-nonlinear} on $\R^-\times(0,T)$, hence $u$ solves
\eqref{eq:pvif-negativo}, with $u(x,0)=u_0(x)$, $u(0,t)=g_1(t)$ and
$u_x(0,t)=g_2(t)$; $u$ is real-valued since $v$, the operators
$\mathcal L^{\lambda_j}_-$, the matrix $A$ and the nonlinearity are real. Since
$w\in X^{s+\alpha,b}$ with $b>\tfrac12$, we have $w\in C([0,T];H^{s+\alpha}(\R^-))$,
and \eqref{eq:left-v-traces} gives $v,u\in C([0,T];H^s(\R^-))$. For the time
traces, Lemma~\ref{lem:duhamel-holmer}(b) at regularity $s+\alpha$ together with
Lemma~\ref{lem:key-nonlinear}, and Lemma~\ref{lem:holmer-5.8}(b) with
\eqref{eq:left-h-est}, give
\[
\psi\,\mathcal DN\in C\big(\R_x;H^{\frac{s+\alpha+1}{3}}(\R^+_t)\big),\qquad
\psi\,\mathcal L^{\lambda_j}_-h_j\in C\big(\R_x;H_0^{\frac{s+\alpha+1}{3}}(\R^+_t)\big),\quad j=1,2 .
\]
Therefore $w\in C(\R^-_x;H^{\frac{s+1+\alpha}{3}}(0,T))$, which completes the proof
of Theorem~\ref{teo:boa-colocacao-left}. 
 Finally, the same argument, with Lemma~\ref{lem:duhamel-holmer}(c) and
Lemma~\ref{lem:holmer-5.8}(c) in place of parts (b), also shows that
$\partial_xw\in C(\R^-_x;H^{\frac{s+\alpha}{3}}(0,T))$. \hfill$\square$

%%%%%%%%%%%%%%%%%%%%%%%%%%%%%%%%%%%%%%%%%%%%%%%%%%%%%%%%%%%%%%%%%%%%%%%%%%%%%%%%%%%
%%%%%%%%%%%%%%%%%%%%%%%%%%%%%%%%%%%%%%%%%%%%%%%%%%%%%%%%%%%%%%%%%%%%
	
%%%%%%%%%%%%%%%%%%%%%%%%%%%%%%%%%%%%%%%%%%%%%%%%%%%%%%%%%%%%%%%%%%%%%%%%%%%%%%

\section*{Acknowledgments}
M. Cavalcante acknowledges the support of CNPq (grant no.~306348/2025-0) and of the CAPES/COFECUB Program (grant no.\ 88887.879175/2023-00).
D. Cezario Rom\~ao thanks the Instituto Federal de Alagoas (IFAL) for granting him leave from his teaching duties to pursue his doctoral studies at the Universidade Federal de Alagoas (UFAL).

\medskip
\subsection*{Data availability statement}
Data sharing is not applicable to this article as no datasets were generated or analysed during the current study.
\medskip

\section*{Declaration of generative AI use}

During the preparation of this work, the authors used Claude (Anthropic, model Fable 5.2) to check computations, verify references, improve the clarity of the exposition, and reorganize Section 6 into more detailed steps. The results, the proofs, and all the estimates are due to the authors, who take full responsibility for the content of the paper, including the accuracy of all references.

%%%%%%%%%%%%%%%%%%%%%%

\end{document}